\documentclass[a4paper,12pt]{amsart}
\usepackage[utf8]{inputenc}
\usepackage{amsfonts}
\usepackage{latexsym}
\usepackage{amssymb}
\usepackage{amsmath}

\usepackage[dvipsnames]{xcolor}

\usepackage[T1]{fontenc}

\usepackage{palatino}
\usepackage[left=2.4cm, top=2.4cm,bottom=2.4cm,right=2.4cm]{geometry}

\usepackage{enumerate}
\usepackage{mathrsfs}
\usepackage{amsthm}
\usepackage{adjustbox}
\usepackage{comment} 

\usepackage{hyperref} 
\hypersetup{
    colorlinks,
    linkcolor=blue,
    citecolor=blue,
    urlcolor=blue
}

\usepackage{graphicx}

\usepackage{caption}
\usepackage{subcaption}
\numberwithin{equation}{section}

\usepackage[leftcaption]{sidecap}
\sidecaptionvpos{figure}{m}

\usepackage[bottom]{footmisc}

\usepackage{tikz}
\usetikzlibrary{arrows.meta}

\usepackage{fancyhdr}
\newtheorem{thm}{Theorem}[section]

\newtheorem{cor}[thm]{Corollary}
\newtheorem{lemma}[thm]{Lemma}
\newtheorem{df}[thm]{Definition}

\newtheorem{conj}[thm]{Conjecture}

\newtheorem{rem}[thm]{Remark}

\newtheorem*{goal}{Goal}

\title{Empirical limits}
\author{Samuel G. G. Johnston and Colin McSwiggen}

\begin{document}

\begin{abstract}
To each vector $a=(a^1,\ldots,a^n)$ in $\mathbb{R}^n$ we associate the empirical measure $\mu_a := \frac{1}{n}\sum_{i=1}^n \delta_{a^i}$ of its coordinates. Through the map $a\mapsto\mu_a$, an operation on subsets of Euclidean space induces an operation on collections of probability measures, which we call its \emph{empirical limit}.
Roughly speaking, we take all vectors whose empirical measures approximate the prescribed laws, perform the operation in Euclidean space, and pass back to empirical measures. For Minkowski addition, convex hulls and permutahedra, we describe the resulting operations in terms of couplings of random variables.

As a first application, we give probabilistic bounds on the asymptotic Horn body in representation theory. These results imply in particular that the free convolution $\mu\boxplus\nu$ of two compactly supported laws is the law of $X+Y$ under a coupling in which $X\sim\mu$ and the law of $Y$ is dominated by $\nu$ in convex order.

As a second application, we formulate a version of Talagrand's creating convexity problem for general operations (such as dilated Minkowski addition) on sets and general background product measures $\mu^{\otimes n}$. For each $\mu$ with finite first moment and each $\varepsilon>0$, we show that if $(K_n)_{n\geq1}$ is a sequence of convex sets with $\mu^{\otimes n}(K_n)\geq\varepsilon$, then the sets $\{\mu_a:a\in K_n\}$ are asymptotically dense in the set of laws dominated by $\mu$ in convex order. It follows that if an operation creates convexity with respect to $\mu$, then its empirical limit, applied to $\{\mu\}$, must contain every law dominated by $\mu$ in convex order.

\end{abstract}

\maketitle


\vspace{0.5em} \noindent\textbf{Keywords:} Permutahedra, permutons, convex order, stochastic domination, majorisation,
couplings, empirical measures, Minkowski sums, Horn bodies, Horn problem,
free probability, free convolution.



\section*{AI Disclosure}

This project was initiated, and the proofs of the core results outside of Section \ref{sec:tal} were completed, before the recent explosion in generative AI capabilities in mathematics. The authors used Anthropic's \textit{Claude Opus 5.5}  and OpenAI's \emph{ChatGPT 6.0-6.3} models for light proofreading, literature search, and tidying up proofs. AI helped improve several of our proofs, and made integral contributions to the proofs of the density theorems for convex sets (Theorem \ref{thm:convexdensity} and Theorem \ref{thm:densityconverse}). 

\section{Introduction}

\subsection{Motivation}
 How do we picture a vector with a large number of coordinates? One natural starting point is to ask what we would see if we picked a coordinate at random. For a vector $a=(a^1,\ldots,a^n)$ in $\mathbb{R}^n$, the law of a uniformly chosen coordinate is its \textbf{empirical coordinate measure}
\begin{align} \label{eq:empirical}
\mu_a := \frac{1}{n}\sum_{i=1}^n \delta_{a^i}.
\end{align}

The goal of this article is the following.

\begin{goal}
Understand how the map $a \mapsto \mu_a$ interacts with operations in finite-dimensional Euclidean space, with particular emphasis on their asymptotic behaviour as $n \to \infty$.
\end{goal}

Take, for instance, the addition of vectors. Given empirical coordinate measures $\mu_a$ and $\mu_b$ associated with $a,b \in \mathbb{R}^n$, what can we say about $\mu_{a+b}$? And if we allow $\mu_a$ and $\mu_b$ to range over prescribed collections $\mathcal{A}$ and $\mathcal{B}$, which measures can arise as $\mu_{a+b}$? This is the question we study for Minkowski addition of sets.

More generally, given an operation on subsets of finite-dimensional Euclidean space, we define an associated operation on collections of probability measures, which we call its \textbf{empirical limit}. Besides Minkowski addition, our examples include convex hulls and permutahedra, as well as determining the possible spectra of sums of Hermitian matrices.

\begin{figure}[htbp]
    \centering
    \includegraphics[width=0.85\linewidth]{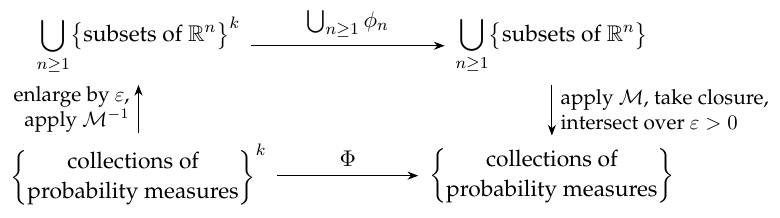}
    \caption{The empirical limit $\Phi$ of a sequence of operations $(\phi_n)_{n\geq 1}$. For example, we might take $\phi_n(A,B) := A+ B$ (Minkowski addition of sets) or $\phi_n(A) = \mathrm{conv}(A)$ (taking the convex hull).}
    \label{fig:empirical-limits}
\end{figure}

Given a subset $A$ of $\mathbb{R}^n$, write $\mathcal{M}(A) := \{\mu_a : a \in A\}$. Conversely, given a collection $\mathcal{A}$ of probability measures, write $\mathcal{M}^{-1}(\mathcal{A}) := \bigcup_{n \geq 1} \{a \in \mathbb{R}^n : \mu_a \in \mathcal{A}\}$. Roughly speaking, to obtain the empirical limit $\Phi$ of a sequence of operations $(\phi_n)_{n \geq 1}$, we first pass from measures to vectors using $\mathcal{M}^{-1}$, apply $\phi_n$ in each dimension $n$, and then pass back to measures using $\mathcal{M}$. Figure~\ref{fig:empirical-limits} illustrates this construction. The precise formulation is Definition~\ref{df:main}.

\subsection{Examples}
 \subsubsection{The empirical limit associated with Minkowski addition}

Let us return to the question about the possible measures $\mu_{a+b}$ that arise from Minkowski addition of sets, $A+B := \{a+b : a\in A,\ b\in B\}$. Given $a,b\in\mathbb{R}^n$, choose an index $I$ uniformly from $\{1,\ldots,n\}$ and set $X=a^I$ and $Y=b^I$. Then $X$ and $Y$ have laws $\mu_a$ and $\mu_b$, respectively. Since we use the same index for both vectors, $X+Y=(a+b)^I$ has law $\mu_{a+b}$. Thus, in short
\begin{align*}
\mu_{a+b} \text{ is the law of $X+Y$, where $X \sim \mu_a$ and $Y \sim \mu_b$}.
\end{align*}
Permuting the coordinates of $b$ preserves both marginal laws but can change the coupling of $X$ and $Y$. Which couplings can arise in this way? In the limit as $n\to\infty$, every coupling can arise. Indeed, given any coupling $(X,Y)$ of two laws with finite first moments, we can choose vectors $a,b\in\mathbb{R}^n$ so that the joint law of $(a^I,b^I)$ converges to that of $(X,Y)$ in the $1$-Wasserstein topology. For collections $\mathcal{A}$ and $\mathcal{B}$ of probability measures on $\mathbb{R}$, the empirical limit of Minkowski addition is thus the operation $(\mathcal{A},\mathcal{B})\mapsto\mathcal{A}+\mathcal{B}$ given by
\begin{equation} \label{eq:m1}
\mathcal{A}+\mathcal{B}
= \overline{\left\{\operatorname{Law}(X+Y) :
   \operatorname{Law}(X)\in\mathcal{A},\
   \operatorname{Law}(Y)\in\mathcal{B}\right\}},
\end{equation}
where $X$ and $Y$ may be coupled in any way. The overline denotes closure in the $1$-Wasserstein topology, discussed in Section~\ref{sec:wassertop}.

\subsubsection{The empirical limit associated with taking convex hulls}
As a second example, consider the operation of taking convex hulls in Euclidean space. We show that its empirical limit sends $\mathcal{A}$ to the closure of the set of laws of convex combinations of random variables with distributions in $\mathcal{A}$. More precisely,
\begin{align} \label{eq:m2}
\mathrm{conv}(\mathcal{A})
= \overline{\left\{
   \operatorname{Law}\!\left(\sum_{i=1}^k \lambda_i Z_i\right)
   : k \geq 1,\ \operatorname{Law}(Z_i) \in \mathcal{A},\
   \lambda_i \geq 0,\ \sum_{i=1}^k \lambda_i = 1
\right\}},
\end{align}
where the $Z_i$ may be coupled in any way.

Even when $\mathcal{A}$ consists of a single measure $\mu$, this operation has an interesting effect. Drawing on known results on finite-dimensional permutahedra, we give several equivalent characterisations of $\mathrm{conv}(\{\mu\})$. In particular, it coincides with the set of probability measures dominated by $\mu$ in the convex order.

\subsection{Comonotone empirical limits}
The empirical limit is \emph{maximal} in the sense that it allows the coordinates of each input vector to be listed in any order. We also define a complementary \emph{minimal} construction, which we call the \textbf{comonotone empirical limit}. Here we require the coordinates of each input vector to be listed in nondecreasing order. Thus, in each dimension, we retain a single representative of each empirical coordinate measure.

This restricts the possible couplings. For instance, the comonotone empirical limits associated with Minkowski addition $(\mathcal{A}+\mathcal{B})_{\mathrm{co}}$ and convex hulls $\mathrm{conv}_{\mathrm{co}}(\mathcal{A})$ are analogous to \eqref{eq:m1} and \eqref{eq:m2}, with the restriction that the random variables are comonotonically coupled: each is its quantile function evaluated at the same uniform random variable on $(0,1)$. For example, $(\{\mu\}+\{\mu\})_{\mathrm{co}}$ consists of the single law of $2Z$ with $Z\sim\mu$, whereas $\{\mu\}+\{\mu\}$ contains the law of $Z_1+Z_2$ for every coupling of $Z_1,Z_2\sim\mu$. The comonotone version is the natural one for the Horn problem below, where eigenvalues are always listed in increasing order.

\subsection{Applications}
We apply the machinery of empirical limits to two problems:

\begin{itemize}
\item The asymptotic \emph{Horn problem} on the possible eigenvalues of sums of Hermitian matrices.
\item \emph{Talagrand's problem on creating convexity}, which concerns whether a sufficient dilation of a Minkowski sum of a large set in any number of dimensions is guaranteed to admit a reasonably large convex subset.
\end{itemize}

\subsubsection{Horn's problem and free convolution}
Our first application is to the Horn problem, which is concerned with the empirical spectrum $\mathrm{spec}(X)$ of an $n$-by-$n$ Hermitian matrix $X$, which is given by
\begin{align*}
\mathrm{spec}(X) := \frac{1}{n} \sum_{i=1}^n \delta_{\lambda_i(X)}, \qquad \lambda_1(X)\leq \cdots \leq \lambda_n(X) \text{ eigenvalues of $X$}.
\end{align*}
 We give bounds on the asymptotic Horn body, which is defined informally by
\begin{align*}
\mathrm{horn}(\{\mu\},\{\nu\}) := \overline{ \{ \mathrm{spec}(X+Y) : \mathrm{spec}(X) \approx \mu, \mathrm{spec}(Y) \approx \nu \} },
\end{align*}
where $X$ and $Y$ range over all $n$-by-$n$ Hermitian matrices (for any $n$) whose empirical spectra approximate $\mu$ and $\nu$ respectively (see Section~\ref{sec:hornapp} for the precise definition).
 By studying how various known characterisations of the Horn polytope in finite dimensions transform under the empirical limit, we are able to prove the inclusions (Theorem~\ref{thm:horn})
\begin{align*}
\mathrm{conv}_{\mathrm{co}}(\{\mu \} + \{\nu\}  ) \subseteq \mathrm{horn}( \{\mu\},\{\nu\} ) \subseteq \{\mu\} + \mathrm{conv}(\{\nu\}).
\end{align*}

The upper inclusion leads to a result on the free convolution. The free convolution $\mu \boxplus \nu$ of probability measures $\mu$ and $\nu$
describes the typical asymptotic spectrum of $X+Y$, where $X$ and $Y$ are large independent unitarily invariant Hermitian matrices with spectra approximating $\mu$ and $\nu$. The free convolution $\mu \boxplus \nu$ lies in the Horn body $\mathrm{horn}( \{\mu\},\{\nu\} )$, and by virtue of the upper inclusion and the characterisation of $\mathrm{conv}(\{\nu\})$ as the set of laws $\preceq_{\mathrm{cx}} \nu$, we see that (Corollary~\ref{cor:free-loose})
\begin{align*}
\mu \boxplus \nu \text{ is the law of $X+Y'$, where $\mathrm{Law}(X) = \mu$ and $\mathrm{Law}(Y') \preceq_{\mathrm{cx}} \nu$}.
\end{align*}
That is, $\mu \boxplus \nu$ is the law of a sum of two random variables such that the law of $X$ is $\mu$ and the law of $Y'$ is dominated in the convex order by $\nu$. Of course, the roles of $\mu$ and $\nu$ can be interchanged here.

\subsubsection{Talagrand's creating convexity problem}

Talagrand \cite{talagafa,talaproblems} asked the following question: if you take a large subset $A$ of $\mathbb{R}^n$ (say, with standard Gaussian measure exceeding $0.9$) and take its $q$-fold Minkowski sum $A + \cdots + A := \{ a_1 + \ldots + a_q : a_i \in A\}$, is a dilation of this Minkowski sum guaranteed to contain a convex subset of size at least $0.1$, \emph{regardless of the underlying dimension}? Talagrand showed that $q=2$ is not big enough, but conjectured that the result might be true for a larger value of $q$. Recent work of Song and of Hua, Song and Tudose \cite{song, HST} established the conjecture with dilation for $q=3$. For related work of Talagrand on Gaussian processes and the geometry of sets, see \cite{talaacta,talaPACM}.

In recent work by the first author \cite{johnston}, a version of this conjecture with $q$-fold convex combinations in place of $q$-fold Minkowski addition was shown to be false for every integer $q$. This motivates the question: when does an operation (such as Minkowski addition or taking $q$-fold convex combinations) applied to large sets force large convex subsets? And is the answer to the question dependent on the background measure being Gaussian? In the present article we generalise the problem in two directions:
\begin{itemize}
\item We consider a general operation in place of Minkowski addition.
\item We consider the problem for a general background product measure $\mu^{\otimes n}$ on $\mathbb{R}^n$ (where $\mu$ has finite first moment) instead of standard Gaussian measure.
\end{itemize}

In other words, suppose that $A$ is a large subset of $\mathbb{R}^n$ (in that $\mu^{\otimes n}(A) \geq 1-\varepsilon$, say). Given an operation $\phi_n$ on subsets of Euclidean space, is $\phi_n(A)$ guaranteed to contain a large convex subset, i.e., of size $\geq \varepsilon$ in every dimension? We say $(\phi_n)_{n \geq 1}$ \textbf{creates convexity} with respect to $\mu$ if this is true for some $\varepsilon > 0$.

To tackle this problem, we first develop an understanding of the image $\mathcal{M}(K) := \{ \mu_a : a \in K\}$ of a large convex subset of Euclidean space under the map $a \mapsto \mu_a$ in \eqref{eq:empirical}. Our main result here (Theorem~\ref{thm:convexdensity}) states that if $\varepsilon>0$ and $K_n\subseteq\mathbb{R}^n$ are convex sets with $\mu^{\otimes n}(K_n)\geq\varepsilon$, then for every $\nu\in\mathrm{conv}(\{\mu\})$ and every $\delta>0$, the set $K_n$ contains a vector $a$ with $W(\mu_a,\nu)<\delta$ for all sufficiently large $n$.
This result gives us a necessary condition for an operation to create convexity that is described in terms of its empirical limit (Theorem~\ref{thm:negativa}):
\begin{align*}
(\phi_n)_{n \geq 1} \text{ creates convexity with respect to $\mu$ only if $\Phi(\{\mu\}) \supseteq \mathrm{conv}(\{\mu\})$},
\end{align*}
where $\Phi(\{\mu\})$ is the empirical limit of $(\phi_n)_{n \geq 1}$ applied to the singleton measure $\mu$, and $\mathrm{conv}(\{\mu\})$ is as in \eqref{eq:m2}, or equivalently, is the set of measures dominated by $\mu$ in the convex order.

In the special case where $\phi_n(A) = L A^{ \oplus q} = \{ L (a_1 + \cdots + a_q) : a_i \in A\}$ is an $L$-dilation of a $q$-fold Minkowski sum, this reads
\begin{align*}
A \mapsto  L A^{ \oplus q} \text{ creates convexity with respect to $\mu$ only if $ L\{\mu\}^{\oplus q} \supseteq \mathrm{conv}(\{\mu\})$},
\end{align*}
where $L\{\mu\}^{\oplus q}$ is the set of laws of $L\sum_{i=1}^q Z_i$, where each $Z_i$ is distributed like $\mu$.

We use this implication to show that for a law $\mu$ of nonzero mean, $LA^{\oplus q}$ fails to create convexity (if $Lq\neq1$). If $\mu$ is centred with support bounded below and unbounded above, the same conclusion holds for every $L>0$ and $q\geq1$; see Corollary~\ref{cor:LAq}.

\subsection{Overview}

\begin{itemize}
\item Section~\ref{sec:mainresults} sets up notation, defines empirical limits and states the main results precisely. Section~\ref{sec:results} records basic properties of these operations.
\item Section~\ref{sec:foundation} identifies the empirical limits of Minkowski sums and convex hulls. Section~\ref{sec:convex} characterises the empirical limit of the convex hull operation, when applied to a single measure, in terms of convex order and permutons.
\item Section~\ref{sec:horn} proves the bounds on the asymptotic Horn body. Section~\ref{sec:tal} studies the empirical measures of vectors in large convex sets and deduces a necessary condition for an operation to create convexity.
\end{itemize}

\section{Definitions and main results}\label{sec:mainresults}

\subsection{The measure map}\label{sec:measuremap}

We start with a few further comments on empirical coordinate measures. Given a vector $a=(a^1,\ldots,a^n) \in \mathbb{R}^n$ and a bijection $\sigma:\{1,\ldots,n\} \to \{1,\ldots,n\}$, define
\begin{align*}
\sigma a := (a^{\sigma^{-1}(1)},\ldots,a^{\sigma^{-1}(n)}).
\end{align*}
Let
\begin{align*}
W_n := \{ a \in \mathbb{R}^n : a^1 \leq \cdots \leq a^n \}
\end{align*}
denote the Weyl chamber. For $a\in\mathbb{R}^n$, write $a^\uparrow$ for the coordinate rearrangement of $a$ in nondecreasing order. Write $\mathcal{M}_n(a)=\mu_a$ for the empirical coordinate measure map in dimension $n$. The measure $\mu_a$ is \textbf{$n$-atomic}, meaning it can be written as a sum of $n$ Dirac masses each of size $1/n$.
The restriction $\mathcal{M}_n:W_n \to \{ \mu \in M_1(\mathbb{R}) : \mu \text{ is $n$-atomic} \}$ of the map $\mathcal{M}_n$ to $W_n$ is a bijection.

For a set $A\subseteq\mathbb R^n$ we write $\mathcal{M}_n(A)=\{\mu_a:a\in A\}$. Likewise, we can also set
\begin{align*}
\mathcal{M}_n^{-1}(\mathcal{A}) := \{ a \in \mathbb{R}^n : \mu_a \in \mathcal{A}\}.
\end{align*}

Note that $\mathcal{M}_n^{-1}(\mathcal{A})$ is empty if $\mathcal{A}$ contains no $n$-atomic measures. More generally, we have the relations
\begin{align} \label{eq:inclusions} \mathcal{M}_n^{-1}(\mathcal{M}_n(A)) &= \mathrm{sym}(A) := \{ \sigma a : a \in A, \sigma \in S_n \} \supseteq A,\\
\mathcal{M}_n(\mathcal{M}_n^{-1}(\mathcal{A})) &= \{ \mu \in \mathcal{A} : \mu \text{ is $n$-atomic} \} \subseteq \mathcal{A}.\label{eq:inclusions2}
\end{align}

\subsection{Couplings and the Wasserstein topology}\label{sec:wassertop}

For many natural choices of $\mathcal{A}$, such as a non-atomic singleton, $\mathcal{M}_n^{-1}(\mathcal{A})$ is empty for every $n$, so we must slightly enlarge sets of measures before pulling them back to vectors. We do this with respect to the 1-Wasserstein metric, which interacts well both with couplings and with the $\ell^1$-topology on Euclidean space. We recall the facts we need; see \cite{villani} for background.

\subsubsection{Couplings}
If $\mu$ is a probability measure on a measurable space $E$, and $\phi:E \to E'$ is a measurable function between measurable spaces, we can define the pushforward measure $\phi_\# \mu$ on $E'$ by setting, for subsets $A$ of $E'$, ${(\phi_\#\mu)(A)} := \mu(\phi^{-1}(A))$.
If $\mu_1,\ldots,\mu_k$ are probability measures on a measurable space $E$, a \textbf{coupling} $\Pi$ of these probability measures is simply a probability measure on $E^k$ with the property that the pushforward under projection onto the $i^{\text{th}}$ component is $\mu_i$. In other words,
\begin{align*}
(p_i)_\# \Pi = \mu_i,
\end{align*}
where $p_i:E^k \to E$ is the $i^{\text{th}}$ projection map, defined by $p_i(x_1,\ldots,{ x_k}) := x_i$.
If $(Z_1,\ldots,Z_k)$ is a random vector in $E^k$ distributed according to a coupling $\Pi$, we will sometimes refer to $\Pi$ as a coupling of $(Z_1,\ldots,Z_k)$.
It is also possible to define couplings of a sequence of measures $(\mu_1,\mu_2,\ldots)$ (or equivalently, a sequence of random variables $(Z_1,Z_2,\ldots)$) by reiterating the above discussion with $k = \infty$.

\subsubsection{Quantile functions and comonotone couplings}
If $\mu$ is a probability measure on $\mathbb{R}$, its \textbf{quantile function} $Q_\mu:(0,1) \to \mathbb{R}$ is {defined by $Q_\mu(t):=\inf\{x\in\mathbb{R}:\mu((-\infty,x])\geq t\}$ and has the property that}
\begin{align*}
\int_{-\infty}^\infty f(x) \mu(\mathrm{d}x) = \int_{(0,1)} f(Q_\mu(t))\mathrm{d}t
\end{align*}
for all bounded and measurable $f:\mathbb{R} \to \mathbb{R}$.
The above property is equivalent to the fact that if $U$ is a uniform random point in $(0,1)$, then the random variable $Q_\mu(U)$ has law $\mu$.

We say a collection $(Z_1,Z_2,\ldots)$ of random variables with marginal laws $\mu_i$ are coupled in the \textbf{comonotone coupling} if $(Z_1,Z_2,\ldots)$ has the same law as $(Q_{\mu_1}(U),Q_{\mu_2}(U),\ldots)$ where $U$ is a single uniform $(0,1)$-random variable recycled in each slot. In other words, for a collection of random variables with prescribed marginal laws, the comonotone coupling gives the strongest positive dependence possible.

\subsubsection{The Wasserstein metric}

Let
\begin{align*}
M_1(\mathbb{R}) := \left\{ \text{probability measures $\mu$ on $\mathbb{R}$ :} \int_{-\infty}^\infty |x| \mu(\mathrm{d}x) < \infty \right\}
\end{align*}
denote the space of integrable probability measures on the real line. For the sake of brevity, we will assume through the remainder of the article that every measure we consider lies in $M_1(\mathbb{R})$. 

We endow $M_1(\mathbb{R})$ with the Wasserstein (strictly speaking, $1$-Wasserstein) metric, defined by
\begin{align} \label{eq:wasserdef}
W(\mu,\mu') := \inf \{ \mathbb{E}[ |X'-X|] : X \sim \mu, X' \sim \mu' \},
\end{align}
where the infimum ranges over all couplings of $\mu$ and $\mu'$.
The comonotone coupling achieves the infimum in \eqref{eq:wasserdef}, and from this we can see that the Wasserstein distance between probability measures on $\mathbb{R}$ is equal to the $L^1$ distance between their quantile functions:
\begin{align} \label{eq:gooduse}
W(\mu,\mu') = \int_{(0,1)} |Q_{\mu'}(t) - Q_\mu(t)| \mathrm{d}t.
\end{align}

We observe that for all $a,b \in \mathbb{R}^n$ we have the inequality
\begin{align} \label{eq:ineq}
W(\mu_a,\mu_b) \leq {d_1(a,b)} := \frac{1}{n}\lVert b-a\rVert_1,
\end{align}
with equality if $a$ and $b$ have their coordinates listed in the same order. In particular, equality holds in \eqref{eq:ineq} when $a,b \in W_n$.

Convergence in the Wasserstein metric is equivalent to weak convergence plus convergence of first absolute moments. By \cite[Theorem 6.18]{villani2}, $(M_1(\mathbb{R}),W)$ is a complete metric space.

\subsubsection{Enlargement of $\mathcal{A}$}

For $\varepsilon>0$ and $\mathcal{A}\subseteq M_1(\mathbb{R})$, write $\mathcal{A}^\varepsilon := \{\nu\in M_1(\mathbb{R}) : W(\nu,\mu)<\varepsilon \text{ for some } \mu\in\mathcal{A}\}$ for the $\varepsilon$-enlargement of $\mathcal{A}$, and $A^{n,\varepsilon} := \mathcal{M}_n^{-1}(\mathcal{A}^\varepsilon)$. After this small enlargement, every law is approximated by empirical coordinate measures in high dimensions:

\begin{lemma}\label{lem:open}
Let $\mathcal{A}$ be a non-empty collection of probability measures in $M_1(\mathbb{R})$ and $\varepsilon > 0$. Then for all sufficiently large $n$, the set $A^{n,\varepsilon} = \mathcal{M}_n^{-1}(\mathcal{A}^\varepsilon)$ is nonempty.
\end{lemma}

\subsection{Empirical limits}

As mentioned above, we are interested in how various `operations' on subsets of Euclidean space interact with the map $a \mapsto \mu_a$. To tackle this question, we give a broad but robust definition of an operation:

\begin{df}
Let $k \geq 1$ be an integer. An \textbf{operation} with $k$ inputs is a sequence $(\phi_n)_{n \geq 1}$ such that for each $n$, $\phi_n$ takes a $k$-tuple of subsets of $\mathbb{R}^n$ and outputs a single subset of $\mathbb{R}^n$ in a way that is inclusion preserving, meaning that if $A_i \subseteq B_i$ for $i = 1, \dots, k$, then $\phi_n(A_1, \dots, A_k) \subseteq \phi_n(B_1, \dots, B_k)$.
\end{df}

The three prototypical examples of operations to keep in mind for $k =1,2,2$ respectively are
\begin{align*}
\phi_n(A) &:= \mathrm{conv}(A) = \text{convex hull of $A$}\\
\phi_n(A,B) &:= A+B = \text{Minkowski sum of $A$ and $B$}\\
\phi_n(A,B) &:= \mathrm{horn}(A,B) = \text{union of Horn polytopes across $A$ and $B$},
\end{align*}
where the latter set $\mathrm{horn}(A,B)$ is the set of possible eigenvalues of the sum of two $n$-by-$n$ Hermitian matrices $X$ and $Y$ such that the eigenvalues of $X$ lie in $A$, and the eigenvalues of $Y$ lie in $B$ (when listed in some order), for $A,B$ subsets of $\mathbb{R}^n$.

Now we come to our central definition:

\begin{df}[Empirical limits and comonotone empirical limits] \label{df:main}
Given an operation $(\phi_n)_{n \geq 1}$ with $k$ inputs, its \textbf{empirical limit} is the map
\begin{align*}
\Phi: {\{ \text{subsets of $M_1(\mathbb{R})$} \}^k \to \{ \text{subsets of $M_1(\mathbb{R})$} \}}
\end{align*}
defined by
\begin{align} \label{eq:elim}
\Phi(\mathcal{A}_1,\ldots,\mathcal{A}_k) := \bigcap_{\varepsilon > 0 } \overline{ \bigcup_{n \geq 1} \{ \mu_a : a \in \phi_n(A_1^{n,\varepsilon},\ldots,A_k^{n,\varepsilon}) \} },
\end{align}
where $A_i^{n,\varepsilon} = \mathcal{M}_n^{-1}(\mathcal{A}_i^\varepsilon)$ is the set of vectors in $\mathbb{R}^n$ whose empirical measures lie within Wasserstein distance $\varepsilon$ of a measure in $\mathcal{A}_i$.

The \textbf{comonotone empirical limit} $\Phi_{\mathrm{co}}: {\{ \text{subsets of $M_1(\mathbb{R})$} \}^k \to \{ \text{subsets of $M_1(\mathbb{R})$} \}}$ of $(\phi_n)_{n\geq 1}$ is defined analogously:
\begin{align} \label{eq:elim-co}
\Phi_{\mathrm{co}}(\mathcal{A}_1,\ldots,\mathcal{A}_k) := \bigcap_{\varepsilon > 0 } \overline{ \bigcup_{n \geq 1} \{ \mu_a : a \in \phi_n(B_1^{n,\varepsilon},\ldots,B_k^{n,\varepsilon}) \} },
\end{align}
where $B_i^{n,\varepsilon} := A_i^{n,\varepsilon} \cap W_n$ consists of the vectors in $A_i^{n,\varepsilon}$ whose coordinates are nondecreasing.
\end{df}

\subsection{Minkowski sums and convex hulls}

We will see that many natural examples of empirical limits of operations have explicit descriptions in terms of couplings of random variables.
Our first foundational result, Theorem \ref{thm:foundation}, gives an explicit description of the empirical limits and comonotone empirical limits of weighted Minkowski sums and convex hulls. We believe this result will not be a surprise to researchers in high-dimensional geometry and optimal transport, and while we could not find an explicit reference, related ideas are present in e.g.  \cite{MaoWang2015, MikusinskiSherwoodTaylor1992}. For fixed marginal laws, the set of possible sum laws is the aggregation set of Mao and Wang~\cite{MaoWang2015}. The case of uniform marginals was studied in \cite{MaoWangWang2019}.

Let $\lambda_1,\ldots,\lambda_k \in \mathbb{R}$ be fixed scalars, and let us define an operation $(\phi_n)_{n \geq 1}$ by setting, for subsets $A_1,\ldots,A_k$ of $\mathbb{R}^n$,
\begin{align} \label{eq:scalar}
\phi_n(A_1,\ldots,A_k) := {\lambda_1} A_1 + \ldots + \lambda_k A_k := \left\{ \sum_{i=1}^k \lambda_i a_i : a_i \in {A_i} \right\}.
\end{align}
We call this operation a weighted Minkowski sum.

\begin{thm} \label{thm:foundation}
Write $\Phi(\mathcal{A}_1,\ldots,\mathcal{A}_k) := {\lambda_1} \mathcal{A}_1 + \ldots + \lambda_k \mathcal{A}_k$ for the empirical limit associated with the operation in \eqref{eq:scalar}. Then
\begin{align} \label{eq:sumdef00}
\lambda_1 \mathcal{A}_1 + \ldots + \lambda_k \mathcal{A}_k &= \overline{\left\{ \text{laws of }\sum_{i=1}^k \lambda_i Z_i : Z_i \sim \mu_i \in \mathcal{A}_i \right\}}.
\end{align}
Write $\mathrm{conv}(\mathcal{A})$ and $\mathrm{conv}_{\mathrm{co}}(\mathcal{A})$ for the empirical limit and the comonotone empirical limit associated with the operation $\phi_n(A) = \mathrm{conv}(A)$ of taking the convex hull of a set in $\mathbb{R}^n$. Then
\begin{align} \label{eq:convdef00}
\mathrm{conv}(\mathcal{A}) &= \overline{\left\{ \text{laws of }\sum_{i=1}^k \lambda_i Z_i : {Z_i \sim \mu_i,\ \mu_i \in \mathcal{A}}, k \geq 1, \sum_{i=1}^k \lambda_i = 1, \lambda_i \geq 0 \right\}}.
\end{align}
In each of \eqref{eq:sumdef00} and \eqref{eq:convdef00}, the $(Z_i)$ have any coupling.

The associated comonotone empirical limits are given by the same formulas, with the restriction that the $(Z_i)$ must have the comonotone coupling.
\end{thm}

 Roughly speaking, the comonotonicity requirement in the last statement of Theorem \ref{thm:foundation} means that the $Z_i$ are nondecreasing functions of the same uniform random variable.

\begin{cor}\label{cor:comonotone-quantiles}
A measure $\mu \in M_1(\mathbb{R})$ lies in $\mathrm{conv}_{\mathrm{co}}(\mathcal{A})$
if and only if $Q_\mu$ lies in the closed convex hull in $L^1(0,1)$ of
$\{Q_\nu : \nu \in \mathcal{A}\}$; equivalently, $Q_\mu$ is an $L^1$ limit of
finite convex combinations of quantile functions of measures in $\mathcal{A}$.
\end{cor}
\begin{proof}
If $\mu$ is the law of $\sum_{i=1}^k \lambda_i Z_i$ where $Z_i \sim \mu_i$ are coupled
comonotonically, then $Q_\mu = \sum_{i=1}^k \lambda_i Q_{\mu_i}$. The claim now follows from
the comonotone analogue of \eqref{eq:convdef00} in Theorem \ref{thm:foundation}, since by \eqref{eq:gooduse} closure in the Wasserstein topology corresponds to closure of quantile functions in $L^1(0,1)$.
\end{proof}

\subsubsection{Equivalent characterisations of $\mathrm{conv}(\{\mu\})$}

For our purposes below it is useful to single out for special attention the empirical limit of the convex hull applied to the singleton $\mathcal{A} = \{ \mu \}$, which will play an important role in our subsequent discussion of Talagrand's creating convexity problem.
By appealing to a well-studied body of work in finite dimensional Euclidean geometry on permutahedra, majorisation, and the like, we are able to prove the following equivalent characterisations of this set, which we call the \textbf{coupling convex hull} of a measure in light of (\ref{eq:convdef00}).

\begin{thm}[Alternative characterisations for the coupling convex hull of a measure] \label{thm:convex}
The coupling convex hull $\mathrm{conv}(\{\mu\})$ of a singleton measure has the following equivalent descriptions:
\begin{enumerate}
\item It is the set of measures dominated by $\mu$ in the convex order,
\begin{align} \label{eq:conv1}
\mathrm{conv}(\{\mu\}) = \{ \nu \in M_1(\mathbb{R}) : \nu \preceq_{\mathrm{cx}} \mu \}.
\end{align}
\item It is the image of $\mu$ under the action of the permutons,
\begin{align} \label{eq:conv2}
\mathrm{conv}(\{\mu\}) =\{ \pi \mu : \pi \text{ a permuton} \}.
\end{align}
\end{enumerate}
\end{thm}
Note that it is implicit in the statement of Theorem \ref{thm:convex} that the right-hand sides of \eqref{eq:conv1} and \eqref{eq:conv2} are closed collections of measures.
See Section \ref{sec:convex} for the definitions of convex order, permutons, and the action of permutons on probability measures. A further classical characterisation is Strassen's celebrated martingale representation theorem \cite{strassen}, which states that $\nu \preceq_{\mathrm{cx}} \mu$ if and only if there exist random variables $(X,Y)$ with $X \sim \nu, Y \sim \mu$ and $X = \mathbb{E}[Y|X]$.

The proof of Theorem \ref{thm:convex} uses ideas from the theory of majorisation in function spaces, initiated in the 1960s and '70s with seminal contributions by Ryff \cite{Ryff1963, Ryff1970}, Day \cite{Day1973} and Chong \cite{Chong1974}, and recently developed for integrable functions over more general measure spaces by Bahrami, Manjegani and Moein \cite{BahramiManjeganiMoein2021, ManjeganiMoein2023}. For the equivalence between majorisation, doubly stochastic orbits and closed convex hulls of rearrangements in $L^1$, see Ryff~\cite[p.~568]{Ryff1967}.

\subsubsection{Coupling convexity and comonotone convexity}

Let us close by defining two related notions for sets of measures. We say that a subset $\mathcal{A}$ of $M_1(\mathbb{R})$ is \textbf{coupling convex} if $ \mathrm{conv}(\mathcal{A}) = \mathcal{A}$
and \textbf{comonotonically convex} if the weaker condition $
\mathrm{conv}_{\mathrm{co}}(\mathcal{A}) = \mathcal{A}
$
holds.

\subsection{Application 1: Horn bodies and free convolution}\label{sec:hornapp}

In this section we discuss our first application of empirical limits to asymptotic Horn bodies and free probability.
Given an $n$-by-$n$ Hermitian matrix $X$, let $\mathrm{eig}(X) \in W_n$ be the ordered vector obtained by listing its eigenvalues in increasing order.
In 1962, Horn \cite{horn} conjectured a solution to the following classical problem:
Given $a,b \in W_n$, characterise the set
\begin{align*}
\mathrm{horn}(a,b) := \{ \mathrm{eig}(X+Y) : \mathrm{eig}(X) = a, \mathrm{eig}(Y) = b \}
\end{align*}
of possible eigenvalues of a sum of two Hermitian matrices with prescribed eigenvalues. We note that $\mathrm{horn}(a,b)$ is a subset of the Weyl chamber $W_n$.

Horn's celebrated 1962 conjecture, which was ultimately proved decades later in a culmination of works by Klyachko \cite{klyachko} and Knutson--Tao \cite{KT}, states that $\mathrm{horn}(a,b)$ is precisely the set of vectors in $W_n$ satisfying a collection of linear inequalities involving the coordinates of $a$ and $b$.

We now consider comonotone empirical limits of Horn bodies.
For subsets $A,B$ of $\mathbb{R}^n$ set
\begin{align} \label{eq:horndef}
\phi_n(A,B) := \mathrm{horn}(A,B) := \bigcup_{a \in A, b \in B} \mathrm{horn}(a^\uparrow,b^\uparrow).
\end{align}
Given subsets $\mathcal{A},\mathcal{B}$ of ${M_1(\mathbb{R})}$, we will define
\begin{align*}
\mathrm{horn}(\mathcal{A},\mathcal{B}) := \text{comonotone empirical limit of $(\phi_n)_{n \geq 1}$ applied to $\mathcal{A},\mathcal{B}$},
\end{align*}
where $(\phi_n)_{n \geq 1}$ is defined in \eqref{eq:horndef}.
We will be particularly interested in the case where $\mathcal{A}$ and $\mathcal{B}$ are singletons, and call sets of the form $\mathrm{horn}(\{\mu\},\{\nu\})$ the asymptotic Horn body associated with $\mu$ and $\nu$. Asymptotic Horn bodies have been studied by Collins and Dykema \cite{ColDyk08, ColDyk11}, who defined them in terms of eigenvalue functions, which are essentially the quantile functions of the measures $\mu,\nu$. For compactly supported laws, Bercovici and Li~\cite{BercoviciLi2006} and Bercovici, Collins, Dykema, Li and Timotin~\cite{BCDLT10} characterised these sets in terms of Horn inequalities for eigenvalue functions.

The following result gives probabilistic bounds on the Horn body.

\begin{thm} \label{thm:horn}
Suppose $\mu$ and $\nu$ have finite first moment. Then
\begin{enumerate}
\item The asymptotic Horn body $\mathrm{horn}(\{\mu\},\{\nu\})$ is comonotonically convex.
\item We have the inclusions
\begin{align*}
\mathrm{conv}_{\mathrm{co}}(\{\mu \} + \{\nu\}  ) \subseteq \mathrm{horn}( \{\mu\},\{\nu\} ) \subseteq \{\mu\} + \mathrm{conv}(\{\nu\}).
\end{align*}
\end{enumerate}
\end{thm}

The latter inclusion says that every measure $\rho$ in $\mathrm{horn}( \{\mu\},\{\nu\} )$ is the law of a sum $X+Y$, where $X \sim \mu$ and $Y$ has a law that is dominated in the convex order by $\nu$.

\subsubsection{Representation for the free convolution}

Suppose that $\mu$ and $\nu$ have compact support, and let $A_n$ and $B_n$ be independent $n$-by-$n$ Hermitian random matrices, one of them unitarily invariant, with uniformly bounded norms and empirical spectra converging to $\mu$ and $\nu$. Then the empirical spectrum of $A_n+B_n$ converges in probability to the free convolution $\mu\boxplus\nu$ \cite{Vinv, PasturVasilchuk2000}. This measure $\mu \boxplus \nu$ is thus naturally an element of $\mathrm{horn}(\{\mu\},\{\nu\})$ (and informally speaking, may even be thought of as `the canonical' element of $\mathrm{horn}(\{\mu\},\{\nu\})$). The upper inclusion in Theorem~\ref{thm:horn} then gives the following representation.

\begin{cor}\label{cor:free-loose}
Suppose that $\mu$ and $\nu$ have compact support. Then the free convolution $\mu \boxplus \nu$ of $\mu$ and $\nu$ is the law of a random variable $X+Y$, where $X$ is distributed like $\mu$ and $Y$ has a distribution dominated in the convex order by $\nu$.
\end{cor}

Recent work has explored the relationship between free convolution and classical couplings of random variables \cite{AJ,hein}, as well as related joint spectral measures \cite{heintracial}.

\begin{rem}
In preparing the present article, the authors wondered whether one in fact has the stronger inclusion
\begin{align*}
\mu \boxplus \nu \in^? \mathrm{conv}_{\mathrm{co}}(\{\mu\} + \{ \nu\}).
\end{align*}
Indeed this is not the case.  With the help of AI, we determined that the measures
\begin{align*}
\mu := \text{uniform measure on $[0,1]$} \qquad \text{and} \qquad
\nu_s := (1-s)\delta_0 + s\delta_{1/4}
\end{align*}
provide a counterexample: $\mu \boxplus \nu_s \notin \mathrm{conv}_{\mathrm{co}}(\{\mu\} + \{ \nu_s\})$ for all sufficiently small $s > 0$. We have omitted a proof of this fact, since the calculations are fairly involved, but the statement is straightforward to verify with an LLM.
\end{rem}

\subsection{Application 2: Talagrand's creating convexity problem}\label{sec:talapp}

We now make precise the creating convexity problem described in the introduction.

\begin{df}[Operations that create convexity]
We say that an operation $(\phi_n)_{n\geq1}$ with $k$ inputs \textbf{creates convexity for $\mu$} if there exists $\varepsilon > 0$ such that for all $n \in \mathbb{N}$ and for all Borel subsets $A_1,\ldots,A_k$ of $\mathbb{R}^n$ with $\mu^{\otimes n}(A_i) \geq 1-\varepsilon$, the set $\phi_n(A_1,\ldots,A_k)$ contains a convex Borel subset $K$ of measure $\mu^{\otimes n}(K) \geq \varepsilon$.
\end{df}

Talagrand was interested in the question of whether sufficiently large Minkowski addition creates convexity when the background measure $\mu$ is equal to the standard Gaussian measure $\gamma(\mathrm{d}x) = e^{ - x^2/2}\mathrm{d}x/\sqrt{2\pi}$, conjecturing the following:

\begin{conj}[Talagrand's creating convexity conjecture]
There exists $L > 0$ and $q \in \mathbb{N}$ such that the operation $(\phi_n)_{n \geq 1}$ given by
\begin{align*}
\phi_n(A) := L \cdot A^{\oplus q} :=  L(\underbrace{A + \cdots + A}_{q\text{ terms}})  \qquad A \subseteq \mathbb{R}^n
\end{align*}
creates convexity when $\mu = \gamma$ is standard Gaussian measure.
\end{conj}

Talagrand proved that $q=2$ does not work. However, there has been a recent breakthrough:

\begin{thm}[Song \cite{song}, Hua--Song--Tudose \cite{HST}]
Talagrand's conjecture is true with $L = 4$ and $q = 3$.
\end{thm}
Conversely, the first author has also proved the following negative result:

\begin{thm}[\cite{johnston}] \label{thm:johnston}
For all $q \geq 1$, the operation
\begin{align*}
\phi_n(A) := \left\{ \sum_{i=1}^q \lambda_i a_i : a_i \in A , \sum_{i=1}^q \lambda_i = 1, \lambda_i \geq 0 \right\}
\end{align*}
of taking all $q$-fold convex combinations of a set $A$ does \emph{not} create convexity for the Gaussian measure $\gamma$.
\end{thm}

In the setting of a general background measure $\mu$, this raises the question: which operations create convexity?
Our fundamental result here is the following theorem that says something about the asymptotic shape of all reasonably large (in terms of product measure) convex sets in high dimensions. It says that the pushforwards of reasonably large convex sets under the empirical measure map are asymptotically close to any element of $\mathrm{conv}(\{\mu\})$. We say that a sequence $(\mathcal{B}_n)_{n\geq1}$ of subsets of $M_1(\mathbb{R})$ is \textbf{asymptotically dense} in $\mathcal{C}\subseteq M_1(\mathbb{R})$ if, for every $\nu\in\mathcal{C}$, every $\delta>0$, and all sufficiently large $n$, the set $\mathcal{B}_n$ contains a law within distance $\delta$ of $\nu$.

\begin{thm}\label{thm:convexdensity}
Let $\mu \in M_1(\mathbb{R})$ and let $\varepsilon > 0$.
Let $(K_n)_{n \geq 1}$ be a sequence of convex Borel sets $K_n \subseteq \mathbb{R}^n$ such that $\mu^{\otimes n}(K_n) \geq \varepsilon$. Then $(\mathcal{M}_n(K_n))_{n \geq 1}$ is asymptotically dense in $\mathrm{conv}(\{ \mu\})$. In particular,
\begin{align*}
\mathrm{conv}(\{\mu\}) \subseteq \overline{ \bigcup_{n \geq 1} \{ \mu_a : a \in K_n \} }.
\end{align*}
\end{thm}

We also have the following converse to Theorem \ref{thm:convexdensity}:

\begin{thm}\label{thm:densityconverse}
Let $\mu,\nu\in M_1(\mathbb R)$ and suppose that $\nu\notin\mathrm{conv}(\{\mu\})$. Then there exist $\delta>0$ and closed convex sets $K_n\subseteq\mathbb R^n$ such that $\mu^{\otimes n}(K_n)\to1$ as $n\to\infty$, yet $W(\mu_a,\nu)\geq\delta$ for every $n\geq1$ and every $a\in K_n$.
\end{thm}

The proof of Theorem \ref{thm:convexdensity} involves an application of concentration of measure on the symmetric group, for which the authors claim no credit as this strategy was developed by AI. Furthermore, the \emph{statement and proof} of the converse Theorem \ref{thm:densityconverse} were initially entirely produced by AI, although we have rewritten them.

Theorem~\ref{thm:convexdensity} indicates that if $\phi_n(A)$ has any hope of containing a large convex set, then whenever $A$ is large, $\phi_n(A)$ must contain vectors whose empirical coordinate measures approximate every element of $\mathrm{conv}(\{\mu\})$. With this in mind we have the following result:

\begin{thm} \label{thm:negativa}
Let $\mu \in M_1(\mathbb{R})$.
Let $\Phi$ be the empirical limit of an operation $(\phi_n)_{n\geq 1}$ with $k$ inputs that creates convexity for $\mu$. Then
\begin{align*}
\mathrm{conv}(\{\mu\}) \subseteq \Phi(\{\mu\},\ldots,\{\mu\}).
\end{align*}
\end{thm}

In particular, in order for an operation of the form $\phi_n(A) := L( A^{\oplus q} )$ to create convexity for a background measure $\mu$, it must be the case that any measure $\nu$ dominated by $\mu$ in the convex order is the law of $L(Z_1 + \cdots + Z_q)$ where $Z_i \sim \mu$ under some coupling, that is, $\mathrm{conv}(\{\mu\}) \subseteq L\{\mu\}^{\oplus q}$.

As a consequence of Theorem \ref{thm:negativa} we can prove the following about laws with nonzero mean and one-sided distributions (such as a centred exponential distribution).
\begin{cor}\label{cor:LAq}
Let $L>0$ and $q\in\mathbb{N}$. The operation $\phi_n(A)=LA^{\oplus q}$ does not create convexity for $\mu$ in either of the following cases:
\begin{enumerate}
\item $\mu$ has nonzero mean and $Lq\neq1$;
\item $\mu$ has mean $0$, and its support is bounded below and unbounded above.
\end{enumerate}
\end{cor}
\begin{proof}
By Theorem~\ref{thm:negativa}, it suffices to show that $L\{\mu\}^{\oplus q}$ does not contain $\mathrm{conv}(\{\mu\})$.
In case (1), let $m\neq0$ be the mean of $\mu$. Every law in $L\{\mu\}^{\oplus q}$ has mean $Lqm\neq m$, whereas $\mu\in\mathrm{conv}(\{\mu\})$ has mean $m$. In case (2), the set of couplings with these fixed marginals is compact in the Wasserstein topology, so the set of laws of the scaled sum is closed. The Dirac mass $\delta_0$ lies in $\mathrm{conv}(\{\mu\})$. However, there is no coupling of random variables $(Z_1,\ldots,Z_q)$ with marginal laws $\mu$ for which $L(Z_1 + \ldots + Z_q) = 0$ almost surely, since $Z_1$ is unbounded above, but $Z_2 + \cdots + Z_q$ is bounded below. It follows that $\delta_0$ does not lie in $L\{\mu\}^{\oplus q}$, and hence $\mathrm{conv}(\{\mu\}) \not\subseteq L\{\mu\}^{\oplus q}$.
\end{proof}

The preceding proof is related to the notion of
$q$-\textbf{complete mixability}, introduced by Wang and Wang
\cite{WangWang2011}. A probability measure $\mu$ with mean $m$
is said to be $q$-completely mixable if there exists a coupling
of random variables $Z_1,\ldots,Z_q$ with common marginal law
$\mu$ such that $\sum_{i=1}^q Z_i = qm$ almost surely. 
In our notation, this is the condition $\delta_{m} \mathrel{\in} \frac{1}{q} \{ \mu\}^{\oplus q}$.
For instance, any measure symmetric about its mean is
$2$-completely mixable. The obstruction to complete mixability
used in case (2) is recorded in
\cite[Remark~2.2]{WangWang2016}.

\section{Basic properties of empirical limits} \label{sec:results}

In this section we list a series of basic properties of empirical limits. 
\subsubsection{Inclusion preserving properties}

Since each operation $\phi_n$ is inclusion-preserving, so is the empirical limit $\Phi$.
Moreover, since, in the setting of Definition \ref{df:main}, ${A_i^{n,\varepsilon} \cap W_n} \subseteq A_i^{n,\varepsilon}$ and $\phi_n$ is inclusion-preserving, we have
\begin{align*}
\Phi_{\mathrm{co}}(\mathcal{A}_1,\ldots,\mathcal{A}_k) \subseteq \Phi(\mathcal{A}_1,\ldots,\mathcal{A}_k).
\end{align*}
Finally, if $(\phi_n)_{n\geq 1}$ and $(\phi_n')_{n \geq 1}$ are operations such that $\phi_n(A_1,\ldots,A_k)$ is contained in $\phi_n'(A_1,\ldots,A_k)$, then we will have the analogous containment for their empirical limits. 

\subsubsection{Invariance under closure}

Since $\mathcal{A}^\varepsilon = \overline{\mathcal{A}}^\varepsilon$, if $\Phi$ is an empirical limit, we have $\Phi(\mathcal{A}_1,\ldots,\mathcal{A}_k) = \Phi(\overline{\mathcal{A}_1},\ldots,\overline{\mathcal{A}_k} )$.

\subsubsection{Linearity properties}

Let $\lambda \in \mathbb{R}\setminus\{0\}$ be a scalar. Let us write $\lambda \cdot \mu$ for the pushforward of the measure under the map $x \mapsto \lambda x$. Then given subsets $A$ of $\mathbb{R}^n$ and $\mathcal{A}$ of $M_1(\mathbb{R})$, we can write $\lambda A := \{ \lambda a : a \in A \}$ and $\lambda \mathcal{A} := \{ \lambda \cdot \mu : \mu \in \mathcal{A} \}$. Note that $\mu_{\lambda a} = \lambda \cdot \mu_a$. Accordingly:
\begin{rem}
If each $\phi_n$ commutes with dilation, in the sense that
\begin{align*}
\phi_n( \lambda A_1,\ldots,\lambda A_k) = \lambda \phi_n(A_1,\ldots,A_k),
\end{align*}
then the empirical limit also commutes with dilation:
\begin{align*}
\Phi( \lambda \mathcal{A}_1,\ldots,\lambda \mathcal{A}_k) = \lambda \Phi(\mathcal{A}_1,\ldots,\mathcal{A}_k).
\end{align*}
\end{rem}
Both convex hulls and Minkowski summation commute with dilation.

\subsubsection{Unions of operations}
We say that an operation $(\phi_n)_{n \geq 1}$ is a \textbf{union of singletons} if
\begin{align*}
\phi_n(A_1,\ldots,A_k) = \bigcup_{a_1 \in A_1,\ldots,a_k \in A_k} \phi_n(\{a_1\},\ldots,\{a_k\} ).
\end{align*}
Since $\Phi$ is inclusion preserving, for such operations we have the inclusion
\begin{align*}
\Phi(\mathcal{A}_1,\ldots,\mathcal{A}_k) \supseteq \bigcup_{ \mu_1 \in \mathcal{A}_1,\ldots,\mu_k \in \mathcal{A}_k } \Phi( \{ \mu_1\} ,\ldots,\{ \mu_k\} ),
\end{align*}
and this inclusion is often an equality in practice.

We note that Minkowski summation is a union-of-singletons operation, whereas taking convex hulls is not a union-of-singletons operation.

On a related note, suppose that we have a collection of operations $\{ (\phi_{n,\iota})_{n \geq 1} : \iota \in \mathcal{I} \}$ indexed by $\iota$ in $\mathcal{I}$. Define the \textbf{union operation} $(\phi_n)_{n \geq 1}$ by $\phi_n(A_1,\ldots,A_k) := \cup_\iota \phi_{n,\iota}(A_1,\ldots,A_k)$. Let $\Phi$ denote the empirical limit of the union operation $(\phi_n)_{n\geq 1}$, and let $\Phi_\iota$ denote the empirical limit of $(\phi_{n,\iota})_{n\geq 1}$. Then we have the inclusion
\begin{align} \label{eq:unioninclusion}
\overline{\bigcup_{\iota} \Phi_{\iota} (\mathcal{A}_1,\ldots,\mathcal{A}_k)}
\subseteq \Phi(\mathcal{A}_1,\ldots,\mathcal{A}_k );
\end{align}
indeed, each $\Phi_{\iota}(\mathcal{A}_1,\ldots,\mathcal{A}_k)$ is patently included in the right-hand side, and the right-hand side is closed.
\subsubsection{Symmetry properties}
Let us observe that if $a$ is a vector in $\mathbb{R}^n$, then $\mu_a$ does not depend on the ordering of the coordinates. More explicitly, if $\sigma \in S_n$ is a permutation on $n$ letters, and $a \in \mathbb{R}^n$ is any vector, then we may define a new vector $\sigma a \in \mathbb{R}^n$ by letting its $i^{\text{th}}$ coordinate be $a^{\sigma^{-1}(i)}$. Then $\mu_{\sigma a} = \mu_a$. Given a subset $A$ of $\mathbb{R}^n$ we define $\mathrm{sym}(A) := \{ \sigma a : a \in A, \sigma \in S_n\}$. 
The following observation is immediate from the definitions:
\begin{rem}
The empirical limit of the sequence $(\mathrm{sym} \circ \phi_n)_{n \geq 1}$ is the same as that of the sequence $(\phi_n)_{n \geq 1}$. 
\end{rem}

\section{Minkowski sums and convex hulls: proof of Theorem~\ref{thm:foundation}} \label{sec:foundation}

\subsection{Copulas and comonotone couplings}\label{sec:copulas}

A $d$-dimensional \textbf{copula} $\pi$ is a coupling of $(\nu,\nu,\ldots,\nu)$ (with $d$ copies of the uniform distribution $\nu$ on $[0,1]$). In other words, a copula is a coupling of uniform random variables $(U_1,\ldots,U_d)$. By Sklar's theorem (see \cite[Theorem~2.10.9]{Nelsen2006}), if $\Pi$ is a coupling of probability measures $(\mu_1,\ldots,\mu_k)$ with quantile functions $(Q_1,\ldots,Q_k)$, there exists a copula $\pi$ such that if $(U_1,\ldots,U_k)$ has law $\pi$, $({Q_1(U_1)},\ldots,Q_k(U_k))$ has law $\Pi$. Conversely, every copula $\pi$ gives rise to a coupling $\Pi$ of $(\mu_1,\ldots,\mu_k)$ this way. If some of the $\mu_i$ have atoms, so that some of the $Q_i$ have regions on which they are constant, different copulas may give rise to the same coupling.

The comonotone copula $\pi$ on $[0,1]^d$ is the law of the random variable $(U,\ldots,U)$ (with the same random variable $U$ uniformly distributed on $[0,1]$ in each of the $d$ slots).
The comonotone copula gives rise to the comonotone coupling of random variables. In particular if $U$ is uniformly distributed on $[0,1]$, the random variable $(Q_{\mu_1}(U),\ldots,Q_{\mu_k}(U))$ is distributed according to the comonotone coupling of $(\mu_1,\ldots,\mu_k)$. 

We will find it useful to metrise the space of measures on $\mathbb{R}^d$. Write $M_1(\mathbb{R}^d)$ for the probability measures $\Pi$ on $\mathbb{R}^d$ with $\int\lVert x\rVert_1\,\Pi(\mathrm{d}x)<\infty$, and endow it with the Wasserstein metric
\begin{align*}
W(\Pi,\Pi') := \inf\{\mathbb{E}[\lVert X'-X\rVert_1] : X\sim\Pi,\ X'\sim\Pi'\}
\end{align*}
induced by the $\ell^1$-norm. 

Lipschitz maps between Euclidean spaces interact nicely with Wasserstein metrics. Indeed, if $f:\mathbb{R}^d\to\mathbb{R}$ is $L$-Lipschitz with respect to the $\ell^1$-norms on each space, then
\begin{align} \label{eq:lippush}
W(f_\#\Pi,f_\#\Pi')\leq L\,W(\Pi,\Pi'),
\end{align}
since if $(X,X')$ couples $\Pi$ and $\Pi'$, then $(f(X),f(X'))$ couples $f_\#\Pi$ and $f_\#\Pi'$. In particular, the projections $p_i:\mathbb{R}^k\to\mathbb{R}$ are $1$-Lipschitz, and $T(x)=\sum_i\lambda_ix_i$ is $\Lambda$-Lipschitz with $\Lambda=\sum_i|\lambda_i|$.

 Keeping the copula fixed lets us perturb the marginals of a coupling while controlling the change in its joint law. This procedure satisfies good stability properties in the Wasserstein metric:
\begin{lemma} \label{lem:similarcoupling}
Let $\mu_1,\ldots,\mu_k, \mu_1',\ldots,\mu_k'$ be probability measures on $\mathbb{R}$. Let $\Pi$ be a coupling of $\mu_1,\ldots,\mu_k$. Then there exists a coupling $\Pi'$ of {$\mu_1',\ldots,\mu_k'$} with the property that 
\begin{align*}
W(\Pi,\Pi') \leq \sum_{i=1}^k W(\mu_i,\mu_i').
\end{align*}
\end{lemma}
\begin{proof}
Let $\pi$ be a copula associated with $\Pi$. Let $(U_1,\ldots,U_k) \sim \pi$, and let $\Pi'$ be the law of $(Q'_1(U_1),\ldots,Q'_k(U_k))$ where $Q_i'$ is the quantile function of {$\mu_i'$} {and $Q_i$ is the quantile function of $\mu_i$}. Then
\begin{align*}
W(\Pi,\Pi') \leq \mathbb{E}\left[ \sum_{i=1}^k |Q_i'(U_i) - Q_i(U_i) | \right] = \sum_{i=1}^k W(\mu_i,\mu_i'),
\end{align*}
as required. 
\end{proof}

\subsection{The Glivenko--Cantelli theorem in Wasserstein metric}
Throughout the article the following idea will play a fundamental role:

\begin{lemma} \label{lem:dimensionapprox}
Let $\Pi$ be a probability measure on $\mathbb{R}^d$ such that ${\int_{\mathbb{R}^d} \sum_{i=1}^d |x_i| \,\Pi(\mathrm{d}x) < \infty}$. Then for all $\varepsilon > 0$ there exists ${N_0 > 0}$ such that {for every $N \geq N_0$ there exist} points $x_1,\ldots,x_N \in \mathbb{R}^d$ such that if 
\begin{align*}
\Pi' := \frac{1}{N} \sum_{i=1}^N \delta_{x_i} 
\end{align*}
then $W(\Pi,\Pi') < \varepsilon$. 
\end{lemma}

\begin{proof}
According to the Glivenko--Cantelli theorem for Wasserstein distances \cite{FG}, if $(X_1,X_2,\ldots)$ are independent and identically distributed like $\Pi$, and ${\Pi_N}$ is their empirical distribution on $\mathbb{R}^d$, then $W(\Pi_N,\Pi)$ converges to zero almost surely. Now fix one such realisation. 
\end{proof}
Let us highlight that Lemma \ref{lem:open} follows as a consequence:

\begin{proof}[Proof of Lemma \ref{lem:open}]
Choose $\mu\in\mathcal A$. By Lemma~\ref{lem:dimensionapprox} with $d=1$, for every sufficiently large $n$ there is a vector $a\in\mathbb R^n$ with $W(\mu_a,\mu)<\varepsilon$. Thus $\mu_a\in\mathcal A^\varepsilon$.
\end{proof}

\subsection{Derivation of the empirical limits for Minkowski sums and convex hulls}

The two identities of Theorem \ref{thm:foundation} for empirical limits are

\begin{align}\label{eq:sumdef}
\lambda_1 \mathcal{A}_1 + \ldots + \lambda_k \mathcal{A}_k &= \overline{\left\{ \text{laws of }\sum_{i=1}^k \lambda_i Z_i : Z_i \sim \mu_i \in \mathcal{A}_i \right\}},
\end{align}
\begin{align}\label{eq:convdef}
\mathrm{conv}(\mathcal{A}) &= \overline{\left\{ \text{laws of }\sum_{i=1}^k \lambda_i Z_i : {Z_i \sim \mu_i,\ \mu_i \in \mathcal{A}}, k \geq 1, \sum_{i=1}^k \lambda_i = 1, \lambda_i \geq 0 \right\}}.
\end{align}

First we prove \eqref{eq:sumdef}. 

\begin{proof}[Proof of \eqref{eq:sumdef}]

Let $\mathcal{A}_1,\ldots,\mathcal{A}_k$ be subsets of $M_1(\mathbb{R})$, and let $\mathcal{B}$ denote the left-hand side of \eqref{eq:sumdef} and let $\mathcal{C}$ denote the right-hand side. We aim to show $\mathcal{B} = \mathcal{C}$. 

First we show $\mathcal{C} \subseteq \mathcal{B}$. Let $\mathcal{B}_\varepsilon := \overline{ \bigcup_{n \geq 1} \{ \mu_a : a \in \lambda_1 A_1^{n,\varepsilon} + \cdots + \lambda_k A_k^{n,\varepsilon} \} }$, where we recall $A_i^{n,\varepsilon} := \{a \in \mathbb{R}^n : \mu_a \in \mathcal{A}_i^\varepsilon \}$. We need to show $\mathcal{C} \subseteq \mathcal{B}_\varepsilon$ for every $\varepsilon > 0$. 
Since $\mathcal{B}_\varepsilon$ is closed, it is enough to consider $\mu$ in the set whose closure defines $\mathcal{C}$, and to show that for every $\delta>0$ some element of $\mathcal{B}_\varepsilon$ lies within $\delta$ of $\mu$. Let $\mu$ be the law of ${\sum_{i=1}^k \lambda_i Z_i}$. Then $\mu = T_\# \Pi$, for some coupling $\Pi$ of $(\mu_1,\ldots,\mu_k)$ where $\mu_i \in \mathcal{A}_i$, with $T$ as defined below. 

By Lemma \ref{lem:dimensionapprox}, for every $\rho > 0$ we can choose $x_1,\ldots,x_n \in \mathbb{R}^k$ such that 
\begin{align*}
\Pi' := \frac{1}{n}\sum_{j=1}^n \delta_{x_j}  \qquad \text{satisfies} \qquad W(\Pi,\Pi') < \rho.
\end{align*}
For each $1 \leq i \leq k$, define a vector $a_i \in \mathbb{R}^n$ by letting $a_{i,j} = \text{$i^{\text{th}}$ component of $x_j$}$. Equivalently, if $p_i: \mathbb{R}^k \to \mathbb{R}$ is the $i^{\text{th}}$ projection map, we have
\begin{align*}
(p_i)_\# \Pi' = \mu_{a_i}.
\end{align*}
Of course, we also have $(p_i)_\# \Pi = \mu_i$. 

Let $T:\mathbb{R}^k \to \mathbb{R}$ {be} given by $T(x_1,\ldots,x_k) = {\lambda_1 x_1} + \ldots + \lambda_k x_k$. Then if $a = \lambda_1 a_1 + \cdots + \lambda_k a_k$ we have
\begin{align*}
T_\# \Pi' = \mu_a.
\end{align*}
Now $p_i$ is $1$-Lipschitz and $T$ is $\Lambda$-Lipschitz with $\Lambda = {\sum_{i=1}^k |\lambda_i|}$. It follows that
\begin{align} \label{eq:kazuo1}
W(\mu_a,\mu) = W(T_\# \Pi', T_\# \Pi) \leq \Lambda W(\Pi',\Pi) \leq \Lambda \rho
\end{align}
and
\begin{align} \label{eq:kazuo2}
 W(\mu_{a_i},\mu_i) = W((p_i)_\# \Pi', (p_i)_\# \Pi ) \leq W({\Pi',\Pi}) \leq \rho.
\end{align}
Now by \eqref{eq:kazuo2}, provided $\rho < \varepsilon$, we have $a_i \in A_i^{n,\varepsilon}$ for each $1 \leq i \leq k$, and accordingly $a \in \lambda_1 A_1^{n,\varepsilon} + \cdots + \lambda_k A_k^{n,\varepsilon}$. It follows that, provided $\Lambda \rho < \delta$, we have found a probability measure $\mu' = \mu_a$ in $\{ \mu_a : a \in \lambda_1 A_1^{n,\varepsilon} + \cdots + \lambda_k A_k^{n,\varepsilon} \}$ such that $W(\mu_a,\mu) < \delta$. This seals the proof that $\mathcal{C} \subseteq \mathcal{B}$. 

\medskip
We turn to showing that $\mathcal{B} \subseteq \mathcal{C}$. First we claim that for all $\varepsilon > 0, n \in \mathbb{N}, \mu \in \{ \mu_a : a \in \lambda_1 A_1^{n,\varepsilon} + \cdots + \lambda_k A_k^{n,\varepsilon} \}$ there exists $\mu'$ in $\mathcal{C}$ such that $W(\mu,\mu') \leq \Lambda  k \varepsilon$. To see this, note that 
\begin{align*}
\mu_a = (T_\#) \Pi
\end{align*}
for some coupling $\Pi$ of measures $(\mu_1,\ldots,\mu_k)$ with the property that for each $i$ there exists $\mu_i'\in {\mathcal{A}_i}$ with $W(\mu_i,\mu_i') {< \varepsilon}$. By Lemma \ref{lem:similarcoupling}, we can find a coupling $\Pi'$ of $(\mu_1',\ldots,\mu'_k)$ such that $W(\Pi,\Pi') \leq k \varepsilon$.  
Now, by definition, $\mu' := (T_\#)\Pi'$ is an element of $\mathcal{C}$. Moreover,
\begin{align*}
W(\mu,\mu') = W(T_\# \Pi, T_\# \Pi') \leq \Lambda W(\Pi,\Pi') \leq \Lambda k \varepsilon. 
\end{align*}
We have shown that every $\mu \in \{ \mu_a : a \in \lambda_1 A_1^{n,\varepsilon} + \cdots + \lambda_k A_k^{n,\varepsilon} \}$
lies within a distance $\Lambda k \varepsilon$ of an element of $\mathcal{C}$. It follows that every element of $\mathcal{B}_\varepsilon$ has distance at most $\Lambda k\varepsilon$ from $\mathcal{C}$, so that $\mathcal{B}_\varepsilon \subseteq {\overline{B}( \mathcal{C},\Lambda k\varepsilon)}$ (the {closed} ball of radius ${\Lambda k\varepsilon}$ around $\mathcal{C}$). Intersecting over $\varepsilon > 0$ we see that $\mathcal{B} \subseteq \mathcal{C}$. 
\end{proof}

We turn to the proof of \eqref{eq:convdef}. 

\begin{proof}[Proof of \eqref{eq:convdef}]
Let $\mathcal{C}$ denote the right-hand side of \eqref{eq:convdef}. 

First we prove $\mathrm{conv}(\mathcal{A}) \supseteq \mathcal{C}$. Here, we can use the union inclusion \eqref{eq:unioninclusion}. Let 
\begin{align*}
\mathcal{I} := \bigcup_{k \geq 1} \{ (\lambda_1,\ldots,\lambda_k ) : \sum_{i=1}^k \lambda_i = 1 , \lambda_i \geq 0 \}.
\end{align*} 
Then if $\phi_n(A) = \mathrm{conv}(A)$ is the operation of taking the convex hull of a subset $A$ of $\mathbb{R}^n$, we can write $\phi_n(A) = \cup_{\iota} \phi_{n,\iota}(A)$, where for $\iota = (\lambda_1,\ldots,\lambda_k) \in \mathcal{I}$ we have 
\begin{align*}
\phi_{n,\iota}(A) := \lambda_1 A + \cdots + \lambda_k A. 
\end{align*}
Now 
\begin{align*}
\Phi_\iota(\mathcal{A}) = \lambda_1 \mathcal{A} + \cdots + \lambda_k \mathcal{A}.
\end{align*}
However, we have $\mathcal{C} = \overline{ \bigcup_{\iota} \Phi_\iota(\mathcal{A})}$, which is contained in $\mathrm{conv}(\mathcal{A})$ by the union containment \eqref{eq:unioninclusion}. That proves $\mathrm{conv}(\mathcal{A})\supseteq \mathcal{C}$. 

\medskip
Now we prove $\mathrm{conv}(\mathcal{A})\subseteq \mathcal{C}$.
Write $\mathrm{conv}(\mathcal{A}) = \cap_{\varepsilon > 0 } \mathcal{B}_\varepsilon$ where
\begin{align*}
\mathcal{B}_\varepsilon := \overline{ \bigcup_{n \geq 1} \{ \mu_a : a \in \mathrm{conv}(A^{n,\varepsilon}) \}}.
\end{align*}
Let $\mu \in \mathrm{conv}(\mathcal{A})$. Since $\mathcal{C}$ is closed, it is sufficient to show that for every arbitrary $\delta > 0$, there is an element $\mu'$ of $\mathcal{C}$ for which $W(\mu,\mu') \leq \delta$. Choose $\delta/2 > \varepsilon > 0$, then there exists $n$ and $a \in \mathrm{conv}(A^{n,\varepsilon})$ such that $W(\mu_a,\mu) \leq \delta/2$. 
By definition, $a = \lambda_1 a_1 + \cdots + {\lambda_m a_m}$ for some {$m \geq 1$ and} $a_i \in A^{n,\varepsilon}$, or equivalently, $\mu_{a_i} \in \mathcal{A}^\varepsilon$, or equivalently still, there exists ${\mu_i'}$ in $\mathcal{A}$ such that $W(\mu_{a_i},\mu'_i) \leq \varepsilon$. 
Let us write $Q_i$ and $Q_i'$ as shorthand for the respective quantile functions of $\mu_{a_i}$ and $\mu_i'$. Then $\mu_a$ is the law of $\lambda_1 Q_1(U_1) + \ldots + {\lambda_m Q_m(U_m)}$ for some coupling $\pi$ of uniform random variables $(U_1,\ldots,{U_m})$. Let $\mu'$ be the law of $\lambda_1 Q'_1(U_1) + \ldots + {\lambda_m Q'_m(U_m)}$. Then $\mu'$ is plainly an element of $\mathcal{C}$. Conversely,
\begin{align*}
W(\mu_a,\mu') &\leq \mathbb{E}_{(U_1,\ldots,{U_m}) \sim \pi} \left[ \left| \left( \lambda_1 Q'_1(U_1) + \ldots + {\lambda_m Q'_m(U_m)} \right) -  \left( \lambda_1 Q_1(U_1) + \ldots + {\lambda_m Q_m(U_m)} \right)  \right| \right]\\
&\leq \sum_{i=1}^{m} \lambda_i \mathbb{E}[ |Q_i'(U_i) - Q_i({U_i}) | ] \leq \varepsilon \leq \delta/2,
\end{align*}
where we have used the fact that $\lambda_i \geq 0$ and $\sum_{i=1}^{m} \lambda_i = 1$. 

It follows that given our choice $\mu \in \mathrm{conv}(\mathcal{A})$ we found $\mu'$ in $\mathcal{C}$ such that 
\begin{align*}
W(\mu , \mu') \leq W(\mu,\mu_a) + W(\mu_a,\mu') \leq \delta.
\end{align*}
Since $\delta > 0$ was arbitrary, that completes the proof that $\mathrm{conv}(\mathcal{A}) \subseteq \mathcal{C}$. 
\end{proof}

\subsection{Derivation of the comonotone empirical limits}
For comonotone couplings the corresponding identities are

\begin{align}\label{eq:sumdef2}
(\lambda_1 \mathcal{A}_1 + \ldots + \lambda_k \mathcal{A}_k)_{\mathrm{co}} &= \overline{\left\{ \text{laws of }\sum_{i=1}^k \lambda_i Z_i : Z_i \sim \mu_i \in \mathcal{A}_i , Z_i \text{ comonotone}\right\}},
\end{align}
\begin{align}\label{eq:convdef2}
\mathrm{conv}_{\mathrm{co}}(\mathcal{A}) &= \overline{\left\{ \text{laws of }\sum_{i=1}^k \lambda_i Z_i : {Z_i \sim \mu_i,\ \mu_i \in \mathcal{A}}, k \geq 1, \sum_{i=1}^k \lambda_i = 1, \lambda_i \geq 0, Z_i \text{ comonotone} \right\}}.
\end{align}

Before giving the proofs, we make an observation: if $a_1,\ldots,a_k$ are vectors in $W_n$, then
\begin{align*}
\mu_{\lambda_1 a_1 + \cdots + \lambda_k a_k} = \text{law of } \sum_{i=1}^k \lambda_i Z_i, \quad Z_i \sim \mu_{a_i}, \text{ comonotone coupling}.
\end{align*}

\begin{proof}[Proof of \eqref{eq:sumdef2}]
Again let $\mathcal{B}$ and $\mathcal{C}$ denote respectively the left-hand side and right-hand side of \eqref{eq:sumdef2}. 

First we show $\mathcal{C} \subseteq \mathcal{B}$. Writing $\mathcal{B}_\varepsilon := {\overline{\bigcup_{n \geq 1} \left\{ \mu_a : a \in \lambda_1(A_1^{n,\varepsilon}\cap W_n)+\cdots+\lambda_k(A_k^{n,\varepsilon}\cap W_n) \right\}}}$, since each $\mathcal{B}_\varepsilon$ is closed, again {it is enough to consider $\mu$ in the set whose closure defines $\mathcal{C}$}.

In this direction, let $\mu$ be the law of ${\sum_{i=1}^k \lambda_i Z_i}$ where $Z_i \sim \mu_i$ are comonotonically coupled and $\mu_i \in \mathcal{A}_i$. Then $\mu$ is the law of $\lambda_1 Q_{\mu_1}(U) + \ldots + \lambda_k Q_{\mu_k}(U)$ where $U$ is uniformly distributed on $[0,1]$. Fix $\rho>0$ such that $\rho<\varepsilon$ and $\Lambda\rho<\delta$, where $\Lambda=\sum_{i=1}^k|\lambda_i|$. By Lemma \ref{lem:dimensionapprox}, for all sufficiently large $n$ we may choose $a_i \in W_n$ such that $W(\mu_{a_i},\mu_i) \leq \rho$ for every $i$. Set $a = \lambda_1 a_1 + \ldots + \lambda_k a_k$. Then $\mu_a$ is the law of $\sum_{i=1}^k \lambda_i Q_i'(U)$ where $Q_i'$ is the quantile function of $\mu_{a_i}$. Then   
 \begin{align*}
 W(\mu_a , \mu) \leq \mathbb{E} \left[ \left| \sum_{i=1}^k \lambda_i Q_i'(U) - \sum_{i=1}^k \lambda_i Q_i(U) \right| \right] \leq \sum_{i=1}^k {|\lambda_i|} \mathbb{E}[ |Q_i'(U) - Q_i(U) | ] \leq {\Lambda \rho},
 \end{align*}
 so there exists $\mu_a = \mu'$ in $\mathcal{B}_\varepsilon$ such that $W(\mu,\mu') < \delta$, completing the proof that $\mathcal{C} \subseteq \mathcal{B}$. 
\medskip

We now prove that $\mathcal{B} \subseteq \mathcal{C}$. Again, it is sufficient to show that for all $\mu \in \mathcal{B}$ and all $\delta > 0$, there exists $\mu' \in \mathcal{C}$ such that $W(\mu,\mu') \leq \delta$. Let $\mu \in \mathcal{B}$. Then for every $\varepsilon > 0$ there exists $n$ and $a \in \lambda_1 ( A^{n,\varepsilon}_1 \cap W_n ) + \cdots +  \lambda_k ( A^{n,\varepsilon}_k \cap W_n )$ such that $W(\mu,\mu_a) \leq \delta/2$. Again, $\mu_a$ is the law of $\sum_{i=1}^k \lambda_i Q_{\mu_{a_i}}(U)$ where $\mu_{a_i} \in \mathcal{A}^\varepsilon_i$. Choose $\mu_i' \in {\mathcal{A}_i}$ such that $W(\mu_{a_i},\mu_i') \leq \varepsilon$, and let $\mu'$ denote the law of $\sum_{i=1}^k \lambda_i Q_i'(U)$, where $Q_i'$ is the quantile function of $\mu_i'$. We have $\mu' \in \mathcal{C}$, and as above,
\begin{align*}
W(\mu,\mu') \leq {W(\mu,\mu_a)+W(\mu_a,\mu') \leq \delta/2+\Lambda\varepsilon}.
\end{align*}
Choosing $\varepsilon>0$ so that $\Lambda\varepsilon < \delta/2$ completes the proof.
\end{proof}

Finally, we prove \eqref{eq:convdef2}.

\begin{proof}[Proof of \eqref{eq:convdef2}]

Let $\mathcal{C}$ denote the right-hand side of \eqref{eq:convdef2}. The proof of the inclusion $\mathrm{conv}_{\mathrm{co}} (\mathcal{A}) \supseteq \mathcal{C}$ follows from the union inclusion, which is proved identically to how we proved the corresponding containment of \eqref{eq:convdef}.

Thus it remains to establish the reverse inclusion $\mathrm{conv}_{\mathrm{co}}(\mathcal{A}) \subseteq \mathcal{C}$. Write $\mathrm{conv}_{\mathrm{co}}(\mathcal{A}) = {\cap_{\varepsilon>0} \mathcal{B}_{\varepsilon}}$ where \begin{align*}
\mathcal{B}_\varepsilon := \overline{\bigcup_{n \geq 1} \{ \mu_a : a \in \mathrm{conv}(A^{n,\varepsilon} \cap W_n) \} }. 
\end{align*}
If $\mu \in \mathrm{conv}_{\mathrm{co}}(\mathcal{A})$ then $\mu \in \mathcal{B}_\varepsilon$ for every $\varepsilon > 0$. Let $\delta > 0$ be arbitrary, and choose ${\varepsilon>0}$ and $a \in \mathrm{conv}(A^{n,\varepsilon} \cap W_n)$ with $W(\mu_a,\mu) \leq \delta$. 
Then $a = \lambda_1 a_1 + \cdots + {\lambda_m a_m}$ for some {$m\geq1$}, where there exist measures $\mu'_1,\ldots,{\mu'_m}$ in $\mathcal{A}$ such that $W(\mu_{a_i},\mu'_i) {\leq \varepsilon}$. Note that $\mu_a$ is the law of $\sum_{i=1}^{m} \lambda_i Q_{\mu_{a_i}}(U)$. Let $\mu'$ be the law of $\sum_{i=1}^{m} \lambda_i Q_i'(U)$, where $Q_i'$ is the quantile function of $\mu_i'$. Then $\mu'$ lies in $\mathcal{C}$, and moreover
\begin{align*}
W(\mu_a,\mu') \leq \mathbb{E} \left[ \left| \sum_{i=1}^{m} \lambda_i Q_{\mu_{a_i}}(U) - \sum_{i=1}^{m} \lambda_i Q_i'(U) \right| \right] \leq \varepsilon,
\end{align*}
where we have used the fact that $\mathbb{E}[ |Q_i'(U)-Q_{\mu_{a_i}}(U)| ] \leq \varepsilon$ and $\sum_{i=1}^{m} |\lambda_i| = 1$. In particular,
\begin{align*}
W(\mu, \mu') \leq W(\mu,\mu_a) + W(\mu_a, \mu') \leq \delta + \varepsilon.
\end{align*}
Since $\delta$ and $\varepsilon$ were arbitrary, that completes the proof.
\end{proof}

\section{The coupling convex hull of a measure} \label{sec:convex}

In this section we prove Theorem \ref{thm:convex}, which states that the coupling convex hull $\mathrm{conv}(\{\mu\})$, first defined as an empirical limit of taking convex hulls, and characterised through \eqref{eq:convdef}, has alternative characterisations as the set of measures dominated by $\mu$ in convex order, and also as the image of $\mu$ under the action of the permutons.

Theorem~\ref{thm:convex} may be regarded as a limiting analogue of the Hardy--Littlewood--P\'olya theorem in finite-dimensional space. Indeed, convex order plays the role of majorisation, permutons play the role of doubly stochastic matrices, and $\mathrm{conv}(\{\mu\})$ plays the role of the permutahedron $\mathrm{conv}(\mathrm{sym}(\{a\}))$. Lemma~\ref{lem:permstoch} below will make the analogy between doubly stochastic matrices and permutons precise.

\subsection{majorisation and convex order} \label{sec:HLP}

If $a = (a_1,\ldots,a_n)$ and $b = (b_1,\ldots,b_n)$ are vectors in $\mathbb{R}^n$, we say that $a$ majorises $b$, and write $a \succeq b$, if
\begin{align*}
\sum_{i=1}^n a_i = \sum_{i=1}^n b_i, \quad \text{and} \quad \sum_{i=1}^k a^{\uparrow}_i \leq \sum_{i=1}^k b^{\uparrow}_i \qquad \text{for every $1 \leq k \leq n$}.
\end{align*}
An $n$-by-$n$ matrix is doubly stochastic if its entries are nonnegative and its rows and columns sum to $1$.

Recall from Section~\ref{sec:measuremap} that for a permutation $\sigma\in S_n$, the vector $\sigma a := (a_{\sigma^{-1}(1)},\ldots,a_{\sigma^{-1}(n)})$ is obtained by permuting the coordinates of $a$, and that $\mathrm{sym}(\{a\}) := \{\sigma a : \sigma\in S_n\}$.

We are now ready to state the Hardy--Littlewood--P\'olya theorem:

\begin{thm}[Hardy--Littlewood--P\'olya, see e.g. \cite{MOA}] \label{thm:HLP}
For $a,b \in \mathbb{R}^n$, the following are equivalent:
\begin{enumerate}[(i)]
\item $a \succeq b$;
\item $b \in \mathrm{conv}(\mathrm{sym}(\{a\}))$, that is, $b=\sum_{j=1}^m \lambda_j\sigma_j a$ for some permutations $\sigma_j$ and weights $\lambda_j\geq0$ summing to $1$; 
\item $b = Pa$ for some doubly stochastic matrix $P$.
\end{enumerate}
\end{thm}

Given two probability measures $\mu$ and $\nu$ on $\mathbb{R}$ with finite first moments, we say that $\nu$ is dominated by $\mu$ in the convex ordering, and write $\nu \preceq_{\mathrm{cx}} \mu$, if we have the inequality
\begin{align} \label{eq:convineq}
\int_{\mathbb{R}} \varphi(x) \nu(\mathrm{d}x) \leq \int_{\mathbb{R}} \varphi(x) \mu(\mathrm{d}x)
\end{align}
for every convex function $\varphi:\mathbb{R} \to \mathbb{R}$ for which the integrals exist. In order to establish \eqref{eq:convineq}, it is sufficient to show that \eqref{eq:convineq} holds whenever $\varphi$ is convex and Lipschitz continuous.
By noting that $\varphi(x) = x$ and $\varphi(x) = - x$ are both convex functions, we see that $\nu \preceq_{\mathrm{cx}} \mu$ implies that their means must coincide.
An equivalent formulation of convex order is that $\nu \preceq_{\mathrm{cx}} \mu$ if and only if their means agree and their quantile functions satisfy
\begin{align} \label{eq:convquant}
\int_0^t Q_\nu(s)\mathrm{d}s \geq \int_0^t Q_\mu(s) \mathrm{d}s \qquad \text{for all $t \in (0,1)$}.
\end{align}
Convex ordering arises out of majorisation in the following sense. For vectors $a,b \in \mathbb{R}^n$, $a$ majorises $b$ if and only if $\mu_a$ dominates $\mu_b$ in the convex order, i.e.\
\begin{align*}
a \succeq b \iff \mu_a \succeq_{\mathrm{cx}} \mu_b.
\end{align*}

The set $\{\nu : \nu\preceq_{\mathrm{cx}}\mu\}$ is closed. Indeed, let $(\nu_n)_{n\geq1}$ be a sequence of laws dominated by $\mu$ converging to $\nu$ in Wasserstein distance. For every convex Lipschitz function $\varphi$, Wasserstein convergence gives
\begin{align*}
\int\varphi\,\mathrm{d}\nu=\lim_{n\to\infty}\int\varphi\,\mathrm{d}\nu_n\leq\int\varphi\,\mathrm{d}\mu,
\end{align*}
which tells us that the limit measure $\nu$ is also dominated by $\mu$ in convex order.

We define the $n$-atomisation of a measure $\mu$ with quantile function $Q$ to be the probability measure $\mu^{(n)}$ whose quantile function $Q^{(n)}:(0,1) \to \mathbb{R}$ is given by
\begin{align*}
Q^{(n)}(t) := \text{average of $Q$ on $\left( \frac{k-1}{n}, \frac{k}{n} \right]$} = n \int_{(k-1)/n}^{k/n} Q(s)\mathrm{d}s \quad \text{whenever $t \in \left( \frac{k-1}{n}, \frac{k}{n} \right]$}.
\end{align*}
Taking $n$-atomisations approximates measures when $n$ is large
\begin{align} \label{eq:avapprox}
W(\mu^{(n)},\mu) \to 0 \quad \text{as $n \to \infty$}, \qquad \mu \in M_1(\mathbb{R});
\end{align}
see e.g.\ \cite[Lemma 3.11]{JM}.
Taking $n$-atomisations also preserves the convex order:
\begin{lemma} \label{lem:convpreserve}
Let $\nu^{(n)}$ and $\mu^{(n)}$ be $n$-atomisations of probability measures $\nu$ and $\mu$. If $\nu \preceq_{\mathrm{cx}} \mu$, then $\nu^{(n)} \preceq_{\mathrm{cx}} \mu^{(n)}$.
\end{lemma}
\begin{proof}
For $t \in [0,1]$, let $G_\mu(t) := \int_0^t Q_\mu(s)\mathrm{d}s$ denote the integral of a quantile function. We saw in \eqref{eq:convquant} that $\nu \preceq_{\mathrm{cx}} \mu$ if and only if $G_\mu(t) \leq G_\nu(t)$ for all $t \in [0,1]$ with equality at $t=1$.

Note that when $t = k/n$ with $0 \leq k \leq n$ we have
\begin{align*}
G_{\mu^{(n)}}(k/n) = G_{\mu}(k/n) \leq G_\nu(k/n) = G_{\nu^{(n)}}(k/n).
\end{align*}
Now note that the functions $G_{\mu^{(n)}}(t)$ and $G_{\nu^{(n)}}(t)$ are linear on $t$-intervals of the form $\left[ \frac{k-1}{n}, \frac{k}{n} \right]$. Thus since they are both linear on each such interval and $G_{\nu^{(n)}}(t) \geq G_{\mu^{(n)}}(t)$ whenever $t$ is an endpoint, it follows that $G_{\nu^{(n)}}(t) \geq G_{\mu^{(n)}}(t)$ for all $t \in [0,1]$. Moreover, $G_{\nu^{(n)}}(1)=G_\nu(1)=G_\mu(1)=G_{\mu^{(n)}}(1)$, since atomisation preserves the mean.
\end{proof}

\subsection{Permutons}

A \textbf{permuton} $\pi$ is a probability measure on the square $[0,1]^2$ with the property that its pushforwards onto the coordinate axes are uniform.
Equivalently, a permuton is a two-dimensional copula in the sense of Section~\ref{sec:copulas}; these objects have been widely studied in asymptotic combinatorics~\cite{permuton}. We now describe how permutons $\pi$ act on probability measures $\mu$ on the real line. Let $f \in L^1([0,1])$ and let $\pi$ be a permuton.  The disintegration theorem determines a probability measure $\pi(s, \cdot)$ on $[0,1]$ for almost every $s \in [0,1]$. Given a permuton $\pi$ we can then define an operator
\begin{align*}
T_\pi:L^1([0,1]) \to L^1([0,1])
\end{align*}
by setting, for $f \in L^1([0,1])$,
\begin{align*}
(T_\pi f)(s) := \int_0^1 \pi(s, \mathrm{d}t) f(t).
\end{align*}

If $\mu$ is a probability measure on $\mathbb{R}$ with finite first moment, then its quantile function $Q_\mu$ lies in $L^1([0,1])$ and, given a permuton $\pi$, we may define a new measure $\pi \mu$ by setting
\begin{align*}
\pi \mu := \text{law of $T_\pi Q_\mu(U)$, where $U$ is uniform on $[0,1]$}.
\end{align*}
We claim that the action of permutons is a contraction, in the sense that
\begin{align} \label{eq:permcont}
W(\pi \mu , \pi \mu') \leq W(\mu, \mu').
\end{align}
To prove \eqref{eq:permcont}, letting $U$ denote a uniform $[0,1]$ random variable, we have
\begin{align*}
W(\pi \mu , \pi \mu')  &\leq \mathbb{E}[ |T_\pi Q_\mu(U) - T_\pi Q_{\mu'}(U) |] = \int_0^1 |(T_\pi Q_\mu)(s) - (T_\pi Q_{\mu'})(s)| \mathrm{d}s\\
&\leq \int_0^1 \int_0^1 \pi(s,\mathrm{d}t) | Q_\mu(t) - Q_{\mu'}(t)| \mathrm{d}s  = \int_0^1 |Q_\mu(t) - Q_{\mu'}(t)|\mathrm{d}t = W(\mu,\mu').
\end{align*}

To each doubly stochastic matrix we associate a permuton as follows. Let $I_i^{(n)} := \left( \frac{i-1}{n}, \frac{i}{n} \right]$. Given a doubly stochastic matrix $P$ we can define a permuton $\pi^P$ by letting $\pi^P$ have density $nP_{i,j}$ with respect to Lebesgue measure on each square of the form $I_i^{(n)} \times I_j^{(n)}$. Then $\pi^P$ is a permuton, and for $s \in I_i^{(n)}$ the measure $\pi^P(s,\cdot)$ gives mass $P_{i,j}$ to the interval $I_j^{(n)}$.
\begin{lemma} \label{lem:permstoch}
If $a\in W_n$ and $b = Pa$, then $\mu_b = \pi^P \mu_a$.
\end{lemma}
\begin{proof}
Note that  $\pi^P \mu_a$ is the law of $T_{\pi^P} Q_{\mu_a}(U)$, where $U$ is uniform. Now $Q_{\mu_a}(t) = a_j$ for $t \in I_j^{(n)}$. Thus if $s \in I_i^{(n)}$, we have
\begin{align*}
(T_{\pi^P} Q_{\mu_a})(s):= \int_0^1 \pi^P(s,\mathrm{d}t) Q_{\mu_a}(t)
= \sum_{j=1}^n \int_{I_j^{(n)}} \pi^P(s,\mathrm{d}t) Q_{\mu_a}(t) = \sum_{j=1}^n P_{i,j} a_j = b_i.
\end{align*}
Thus $(T_{\pi^P} Q_{\mu_a})(s) = b_i$ for $s \in I_i^{(n)}$. It follows that the law of $T_{\pi^P} Q_{\mu_a}(U)$ is $\mu_b$.
\end{proof}

\subsection{Proof of Theorem~\ref{thm:convex}}

Write $\mathcal{C}_\mu := \{\nu \in M_1(\mathbb{R}) : \nu\preceq_{\mathrm{cx}}\mu\}$ and $\mathcal{P}_\mu := \{\pi\mu : \pi \text{ a permuton}\}$. We prove Theorem~\ref{thm:convex} by establishing the four inclusions
\begin{align*}
\mathrm{conv}(\{\mu\}) \subseteq \mathcal{C}_\mu \subseteq \mathrm{conv}(\{\mu\}), \qquad \mathcal{P}_\mu \subseteq \mathcal{C}_\mu \subseteq \mathcal{P}_\mu.
\end{align*}
The proof strategy is as follows: 
\begin{itemize}
\item $\mathrm{conv}(\{\mu\})\subseteq\mathcal{C}_\mu$: We prove this by applying Jensen's inequality to convex combinations and then using closure.
\item $\mathcal{C}_\mu\subseteq\mathrm{conv}(\{\mu\})$: We replace $\nu$ and $\mu$ by approximate $n$-atomisations, which preserve convex order (Lemma~\ref{lem:convpreserve}), and apply the finite Hardy--Littlewood--P\'olya theorem (Theorem~\ref{thm:HLP}) directly in the definition of the empirical limit.
\item $\mathcal{P}_\mu\subseteq\mathcal{C}_\mu$: We apply Jensen's inequality to the kernel $\pi(s,\cdot)$ of the permuton.
\item $\mathcal{C}_\mu\subseteq\mathcal{P}_\mu$: Here we appeal to a classical theorem of Ryff on majorisation of integrable functions.
\end{itemize}

\begin{proof}[Proof of $\mathrm{conv}(\{\mu\}) \subseteq \mathcal{C}_\mu$]
Since $\mathcal{C}_\mu$ is closed, by \eqref{eq:convdef} it is sufficient to show that whenever $\nu$ is the law of a convex combination $\sum_{i=1}^k \lambda_i Z_i$ of random variables $(Z_1,\ldots,Z_k)$ under a coupling $\Pi$ where $Z_i \sim \mu$ for each $i$, we have $\nu \preceq_{\mathrm{cx}} \mu$. To see this, note that for any convex $\varphi$ we have
\begin{align*}
\int_{-\infty}^\infty \varphi(x)\nu(\mathrm{d}x) = \mathbb{E}_\Pi \left[ \varphi\left( \sum_{i=1}^k \lambda_i Z_i \right) \right] \leq \mathbb{E}_\Pi \left[  \sum_{i=1}^k \lambda_i \varphi(Z_i) \right] = \sum_{i=1}^k \lambda_i \mathbb{E}_\mu [ \varphi(Z_i) ] = \int_{-\infty}^\infty \varphi(x) \mu(\mathrm{d}x).
\end{align*}
Thus $\nu \preceq_{\mathrm{cx}} \mu$.
\end{proof}

By definition of the empirical limit we have
\begin{align*}
\mathrm{conv}(\{\mu\}) = \bigcap_{\varepsilon > 0 }\mathrm{conv}(\{\mu\})_\varepsilon, \qquad \mathrm{conv}(\{\mu\})_\varepsilon := \overline{\bigcup_{n\geq 1} \left\{ \mu_b : b \in \mathrm{conv}(A^{n,\varepsilon}) \right\} },
\end{align*}
where $A^{n,\varepsilon} := \mathcal{M}_n^{-1}(\{\mu\}^\varepsilon).$
\begin{proof}[Proof of $\mathcal{C}_\mu \subseteq \mathrm{conv}(\{\mu\})$]
To prove this inclusion, we need to show that $\mathcal{C}_\mu \subseteq \mathrm{conv}(\{\mu\})_\varepsilon$ for every $\varepsilon > 0$. Since $\mathrm{conv}(\{\mu\})_\varepsilon$ is closed, it is sufficient to establish that for every $\nu \in \mathcal{C}_\mu$, and all $\delta,\varepsilon > 0$, there exists $\nu'$ in $\mathrm{conv}(\{\mu\})_\varepsilon$ such that $W(\nu,\nu') \leq \delta$. 

Choose $n$ sufficiently large that $W(\mu^{(n)},\mu)<\varepsilon$ and $W(\nu^{(n)},\nu)<\delta$, using \eqref{eq:avapprox}. Then by Lemma \ref{lem:convpreserve}, $\nu^{(n)} \preceq_{\mathrm{cx}} \mu^{(n)}$. In particular, take vectors $a, b$ in $\mathbb{R}^n$ such that $\nu^{(n)} = \mu_b$ and $\mu^{(n)} = \mu_a$. Then $b \preceq a$, i.e.\ $b$ is majorised by $a$, so $b \in \mathrm{conv}(\mathrm{sym}(\{a\}))$ by Theorem~\ref{thm:HLP}. 
It follows that $\mu_a \in \{\mu\}^\varepsilon$, so that every permutation of $a$ lies in $A^{n,\varepsilon}$ and $b\in\mathrm{conv}(A^{n,\varepsilon})$. Hence $\nu^{(n)} = \mu_b$ is an element of $\mathrm{conv}(\{\mu\})_\varepsilon$, as required.
\end{proof}

\begin{proof}[Proof of $\mathcal{P}_\mu \subseteq \mathcal{C}_\mu$]
Suppose that $\nu = \pi \mu$ is the image of $\mu$ under a permuton. We would like to show that $\nu \preceq_{\mathrm{cx}} \mu$. Let $\varphi$ be a convex function. Then using the fact that $\pi$ is a permuton, together with Jensen's inequality to obtain the inequality below we have
\begin{align*}
\int_{-\infty}^\infty \varphi(x) (\pi\mu)(\mathrm{d}x) &= \int_0^1 \varphi((T_\pi Q_\mu)(s))\mathrm{d}s = \int_0^1 \varphi \left( \int_0^1 \pi(s,\mathrm{d}t) Q_\mu(t) \right) \mathrm{d}s\\
&\leq \int_0^1 \int_0^1 \pi(s,\mathrm{d}t) \varphi(Q_\mu(t)) \mathrm{d}s = \int_0^1 \varphi( Q_\mu(s)) \mathrm{d}s = \int_{-\infty}^\infty \varphi(x) \mu(\mathrm{d}x).
\end{align*}
Thus $\nu \preceq_{\mathrm{cx}} \mu$, as required.
\end{proof}

\begin{proof}[Proof of $\mathcal{C}_\mu \subseteq \mathcal{P}_\mu$]

Let $\nu \in \mathcal{C}_\mu$. According to Ryff's theorem \cite{Ryff1965} (see also \cite[p.~568]{Ryff1967} and \cite{Day1973}), if \eqref{eq:convquant} holds, there is a doubly stochastic operator $T$ on $L^1([0,1])$ with $Q_\nu=TQ_\mu$. Every doubly stochastic operator on $L^1([0,1])$ is of the form $T_\pi$ for a permuton $\pi$ \cite{DarsowNguyenOlsen1992}. It follows that $\pi\mu$, the law of $T_\pi Q_\mu(U)=Q_\nu(U)$, is $\nu$.
\end{proof}

\section{Horn bodies and free convolution}
\label{sec:horn}

\subsection{Finite-dimensional Horn bounds}
We start by recording some finite-dimensional statements for use in the proof of Theorem \ref{thm:horn}.

Recall that $\mathrm{eig}(X) \in W_n$ denotes the eigenvalue vector of an $n$-by-$n$ Hermitian matrix $X$. For $a,b \in W_n$ we have the subset
\begin{align*}
\mathrm{horn}(a,b) := \{ \mathrm{eig}(X+Y) : \mathrm{eig}(X) = a, \mathrm{eig}(Y) = b \}
\end{align*}
of $W_n$.
Lidskii observed in \cite{lidskii} that the set $\mathrm{horn}(a,b) \subseteq W_n \subseteq \mathbb{R}^n$ lies inside the convex hull of the set of points $\{a + \sigma b: \sigma \in S_n\} \subseteq \mathbb{R}^n$. In other words,
\begin{align} \label{eq:lidskii}
\mathrm{horn}(a,b) \subseteq \mathrm{conv}( \{a\} + \mathrm{sym}( \{b\} ) ) = \{a\} + \mathrm{conv}( \mathrm{sym}(\{b\})),
\end{align}
where the final equality follows from the fact that $\sum_{i=1}^k \lambda_i ( a + \sigma_i b ) = a + \sum_{i=1}^k \lambda_i \sigma_i b$. 
Of course, the roles of $a,b$ in \eqref{eq:lidskii} can be swapped. 
Note that if $c \in a+\mathrm{conv}(\mathrm{sym}(\{b\}))$, we have $\lVert c \rVert_1 = \lVert a + \sum_{i=1}^k \lambda_i \sigma_i b \rVert_1 \leq \lVert a \rVert_1 + \lVert b \rVert_1$, so that in particular
\begin{align} \label{eq:kloser0}
\lVert c \rVert_1 \leq \lVert a \rVert_1 + \lVert b \rVert_1 \qquad \text{for $c \in \mathrm{horn}(a,b)$}.
\end{align}
By a similar argument, we also have
\begin{align} \label{eq:kloser}
\lVert c - a \rVert_1 \leq \lVert b \rVert_1  \qquad \text{for $c \in \mathrm{horn}(a,b)$}.
\end{align}

For every $\sigma\in S_n$, by taking diagonal matrices with diagonals $a$ and $\sigma b$, respectively, we see that
$
(a+\sigma b)^\uparrow\in \mathrm{horn}(a,b).
$
Since $\mathrm{horn}(a,b)$ is convex \cite{klyachko,KT}, it follows that
\begin{align} \label{eq:sortedlower}
\mathrm{conv} \{ (a+\sigma b)^\uparrow : \sigma \in S_n \} \subseteq \mathrm{horn}(a,b).
\end{align}
Combining \eqref{eq:sortedlower} and \eqref{eq:lidskii}, we have
\begin{align} \label{eq:hornsandwich}
\mathrm{conv}( \{ (a+\sigma b)^\uparrow : \sigma \in S_n \} )
\subseteq \mathrm{horn}(a,b)
\subseteq \mathrm{conv}( \{  a + \sigma b : \sigma \in S_n \} ) =\mathrm{conv}( \{a\} + \mathrm{sym}( \{b\} ) ).
\end{align}
\subsection{Proof of Theorem \ref{thm:horn}}

First we show that the Horn body has a certain continuity property.
Recall that if $a,b$ are vectors in $\mathbb{R}^n$, we have
\begin{align} \label{eq:wasserineq}
W(\mu_a,\mu_b) \leq \frac{1}{n}\lVert b-a \rVert_1,
\end{align}
with equality if $a,b$ have their coordinates listed in the same order of size. In particular, 
\begin{align} \label{eq:wasserineq2}
W(\mu_a,\mu_b) =\frac{1}{n}\lVert b-a \rVert_1, \qquad a,b \in W_n.
\end{align}

\begin{lemma} \label{lem:horncontinuity}
Let $a,b,a',b' \in W_n$. For every $c \in \mathrm{horn}(a,b)$,
there exists $c' \in \mathrm{horn}(a',b')$ such that
\begin{align*}
\lVert c'-c\rVert_1 \leq \lVert a'-a\rVert_1 + \lVert b'-b\rVert_1.
\end{align*}
\end{lemma}

\begin{proof}
Let $c = \mathrm{eig}(H)$, where $H := A+UBU^{-1}$, $A := \mathrm{diag}(a)$, $B := \mathrm{diag}(b)$, and $U$ is a unitary matrix, and define $c', H', A', B'$ to be the same quantities with corresponding dashes (but the same choice of $U$).

Using the same choice of $U$ lets us control the size of $\lVert c' - c \rVert_1$ as follows. Let $X := H, Y := H'-H$, so that $X+Y = H'$. Then, with \eqref{eq:kloser} reading $\lVert \mathrm{eig}(X+Y) - \mathrm{eig}(X) \rVert_1 \leq \lVert \mathrm{eig}(Y) \rVert_1$ we have
\begin{align*}
\lVert \mathrm{eig}(H') - \mathrm{eig}(H) \rVert_1 \leq \lVert \mathrm{eig}(H' - H) \rVert_1 = \lVert \mathrm{eig}( A' - A + U (B'-B)U^{-1})  \rVert_1.
\end{align*}
Using \eqref{eq:kloser0} and unitary invariance to control the latter quantity above we have
\begin{align*}
\lVert \mathrm{eig}(H') - \mathrm{eig}(H) \rVert_1 \leq \lVert \mathrm{eig}(H' - H) \rVert_1 &\leq \lVert \mathrm{eig}( A' - A)  \rVert_1 + \lVert \mathrm{eig}(U(B'-B)U^{-1}) \rVert_1\\
&= \lVert a'-a\rVert_1 + \lVert b'-b\rVert_1, 
\end{align*}
as required.
\end{proof}

If $a$ is a vector in $\mathbb{R}^n$, we will write $a^{[r]}$ for the vector in $\mathbb{R}^{nr}$ obtained by simply repeating each coordinate $r$ times in a row. This form of replication does not change empirical coordinate measure, in the sense that $\mu_{a^{[r]}} = \mu_a$, and if $a \in W_n$ then $a^{[r]} \in W_{nr}$.

Note that by taking direct sums of $r$ copies of matrices, we can see that $c \in \mathrm{horn}(a,b)$ implies
\begin{align} \label{eq:hornreplication}
c^{[r]} \in \mathrm{horn}(a^{[r]},b^{[r]}).
\end{align}
This observation was also used in \cite{JM}.

\begin{proof}[Proof of comonotone convexity in Theorem \ref{thm:horn}]
First we prove that the Horn body $ \mathrm{horn}(\{\mu\},\{\nu\})$ is comonotonically convex. Introduce the shorthand $\mathcal{H} := \mathrm{horn}(\{\mu\},\{\nu\})$. Let $\pi_1,\ldots,\pi_k$ be in $\mathcal{H}$ and let $\lambda_i \geq 0$ with $\sum_{i=1}^k \lambda_i=1$. Let $\rho$ be the law of $\sum_{i=1}^k\lambda_i Z_i$, where $Z_i \sim \pi_i$ are comonotonically coupled. We aim to show that $\rho$ is also an element of $\mathcal{H}$. 

In this direction, fix $\varepsilon > 0$. Since each $\pi_i$ lies in $\mathrm{horn}(\{\mu\},\{\nu\})$, by definition there exists $n_i$ and vectors $a_i,b_i,c_i \in W_{n_i}$ such that $c_i \in \mathrm{horn}(a_i,b_i)$ and 
\begin{align} \label{eq:steiner2}
W(\mu_{a_i},\mu) < \varepsilon, \quad W(\mu_{b_i},\nu) < \varepsilon, \quad \text{and} \quad W(\mu_{c_i},\pi_i) < \varepsilon.
\end{align}
By replacing each triple $(a_i,b_i,c_i)$ with its replication $(a_i^{[r_i]},b_i^{[r_i]},c_i^{[r_i]})$, where $r_i := n/n_i$ and $n = \mathrm{lcm}(n_1,\ldots,n_k)$, and using \eqref{eq:hornreplication}, we may assume without loss of generality that $n_1 = \cdots = n_k$. 

Set $a=a_1$ and $b=b_1$. Since the $a_i$ have their coordinates listed in the same order, $\lVert a_i - a \rVert_1 = n W(\mu_{a_i},\mu_{a}) \leq 2n \varepsilon$ for all $i$. Likewise, $\lVert b_i - b \rVert_1 \leq 2n \varepsilon$ for all $i = 1,\ldots,k$. It follows from Lemma \ref{lem:horncontinuity} that for each $i$ there exist $\tilde{c}_i$ in $\mathrm{horn}(a,b)$ such that 
\begin{align} \label{eq:steiner}
\lVert \tilde{c}_i - c_i \rVert_1 \leq 4n\varepsilon,
\end{align}
or equivalently, $W(\mu_{\tilde{c}_i}, \mu_{c_i} ) \leq 4\varepsilon$. 
Since the finite-dimensional Horn body is convex, we have $c := \sum_{i=1}^k \lambda_i \tilde{c}_i \in \mathrm{horn}(a,b)$. Since the vectors $\tilde{c}_i$ are ordered, $Q_{\mu_c} = \sum_{i=1}^k \lambda_i Q_{\mu_{\tilde{c}_i}}$. In particular,
\begin{align*}
W(\mu_c, \rho) & = \int_0^1 |Q_{\mu_c}(t) - Q_\rho(t) |\mathrm{d}t \leq \sum_{i=1}^k \lambda_i \int_0^1 |Q_{\mu_{\tilde{c}_i}}(t) - Q_{\pi_i}(t) | \mathrm{d}t\\ 
&= \sum_{i=1}^k \lambda_i W(\mu_{\tilde{c}_i}, \pi_i)
\leq \sum_{i=1}^k \lambda_i ( W(\mu_{\tilde{c}_i}, \mu_{c_i} ) + W(\mu_{c_i}, \pi_i)) \leq 5 \varepsilon,
\end{align*}
where to obtain the final inequality above we have used the fact that \eqref{eq:steiner} and \eqref{eq:wasserineq2} imply that $W(\mu_{\tilde{c}_i}, \mu_{c_i} ) \leq 4 \varepsilon$, and $W(\mu_{c_i}, \pi_i) \leq \varepsilon$ follows from the definition in \eqref{eq:steiner2}. 
Since $\mathcal{H}$ is closed, it follows that $\rho \in \mathcal{H}$ also.
\end{proof}
 \begin{proof}[Proof of the inclusions in Theorem \ref{thm:horn}]
Again let $\mathcal{H} := \mathrm{horn}(\{\mu\},\{\nu\})$. First we prove 
\begin{align} \label{eq:suminhorn}
\{ \mu\} + \{ \nu \} \subseteq \mathcal{H}. 
\end{align}
Let $\rho$ be the law of $X+Y$ under some coupling $\Pi$ of $\mu$ and $\nu$.
Again using Lemma \ref{lem:dimensionapprox}, there exist empirical measures
\begin{align*}
\Pi_n := \frac{1}{n}\sum_{j=1}^n \delta_{(x_j,y_j)}
\end{align*}
converging to $\Pi$ in Wasserstein distance. Of course, the marginals of $\Pi_n$ converge to $\mu$ and $\nu$ respectively, and the pushforward of $\Pi_n$ under the map $(x,y)\mapsto x+y$ converges in Wasserstein distance to the law of the sum under $\Pi$.

Note that the Hermitian matrices $X_n = \mathrm{diag}(x_1,\ldots,x_n)$ and $Y_n = \mathrm{diag}(y_1,\dots,y_n)$ have empirical spectra converging to $\mu$ and $\nu$ respectively, and the empirical spectrum of their sum converges to the law $\rho$ of the sum $X+Y$ under $\Pi$. It follows that $\rho \in \mathcal{H}$. 

Taking closures and using \eqref{eq:sumdef} proves
\eqref{eq:suminhorn}.

Since $\mathcal{H}$ is comonotonically convex, and $\mathrm{conv}_{\mathrm{co}}(\cdot)$ preserves inclusion, we have
\begin{align*}
\mathrm{conv}_{\mathrm{co}}( \{ \mu \} + \{ \nu \} ) \subseteq \mathcal{H} := \mathrm{horn}(\{\mu\},\{\nu\}),
\end{align*}
establishing the lower inclusion in Theorem \ref{thm:horn}.
\medskip

It remains to prove the upper inclusion, which states that
\begin{align*}
\mathcal{H} \subseteq \{ \mu \} + \mathrm{conv}( \{ \nu \} ).
\end{align*}
In this direction let $\rho \in \mathcal{H}$ and fix $\varepsilon>0$.
By the definition of the empirical limit, there exist
$n \geq 1$ and $a,b,c \in W_n$ such that
$c \in \mathrm{horn}(a,b)$ and we have each of
\begin{align*}
W(\mu_a,\mu)<\varepsilon,\qquad
W(\mu_b,\nu)<\varepsilon,\qquad
W(\mu_c,\rho)<\varepsilon.
\end{align*}
By Lidskii's theorem,
\begin{align*}
c-a \in \mathrm{conv}(\mathrm{sym}(\{b\})).
\end{align*}
Combining this result with the Hardy--Littlewood--P\'olya theorem (Theorem~\ref{thm:HLP}), we see that there exists a doubly stochastic matrix $P$
such that $c=a+Pb$.

Set $\beta:=\mu_{Pb}$. By Lemma \ref{lem:permstoch},
there exists a permuton $\pi$ such that $\beta=\pi\mu_b$.
Define $\beta':=\pi\nu$. By Theorem \ref{thm:convex},
$\beta' \in \mathrm{conv}(\{\nu\})$, and the contraction
inequality \eqref{eq:permcont} gives
\begin{align*}
W(\beta,\beta')
=W(\pi\mu_b,\pi\nu)
\leq W(\mu_b,\nu)
<\varepsilon.
\end{align*}

Let $I$ be a random variable uniformly distributed on $\{1,\ldots,n\}$, and let $\Pi$
denote the law of the $\mathbb{R}^2$-valued random variable $(a^I,(Pb)^I)$.
Then $\Pi$ is a coupling of $\mu_a,\beta$, and the sum
of its two components has law $\mu_c$.
By Lemma \ref{lem:similarcoupling}, there exists a coupling
$\Pi'$ of $\mu,\beta'$ such that
\begin{align*}
W(\Pi,\Pi')
\leq W(\mu_a,\mu)+W(\beta,\beta')
<2\varepsilon.
\end{align*}
Let $\rho'$ denote the law of the sum of the two components
under $\Pi'$. Since $\beta' \in \mathrm{conv}(\{\nu\})$,
\eqref{eq:sumdef} implies that
\begin{align*}
\rho' \in \{\mu\}+\mathrm{conv}(\{\nu\}).
\end{align*}
Finally, the map $T:\mathbb{R}^2 \to \mathbb{R}$ given by $T(x,y) = x+y$ is $1$-Lipschitz with respect to the natural $\ell^1$ metrics on both spaces. It follows from \eqref{eq:lippush} that, noting $\mu_c = T_\# \Pi$ and $\rho' = T_\# \Pi'$ we have $W(\mu_c,\rho') \leq W(\Pi,\Pi')$. 
Thus altogether we have
\begin{align*}
W(\rho,\rho')
\leq W(\rho,\mu_c)+W(\mu_c,\rho')\leq W(\rho,\mu_c)+W(\Pi,\Pi')
<3\varepsilon.
\end{align*}
Since $\varepsilon>0$ was arbitrary and
$\{\mu\}+\mathrm{conv}(\{\nu\})$ is closed,
we conclude that
$\rho \in \{\mu\}+\mathrm{conv}(\{\nu\})$, thereby completing the proof.

\end{proof}

\section{Large convex sets and creating convexity}
\label{sec:tal}
In this section we prove Theorems~\ref{thm:convexdensity}, \ref{thm:densityconverse} and~\ref{thm:negativa}.

\subsection{Proof of Theorem \ref{thm:convexdensity}}

Recall that, as a consequence of the case $d=1$ of Lemma \ref{lem:dimensionapprox}, for any $\varepsilon > 0$ we can find an $n \in \mathbb{N}$ and a vector $a$ in $W_n$ with $W(\mu_a,\mu) \leq \varepsilon$. The following lemma is a generalisation of this fact, stating that the law of a convex combination of random variables distributed like $\mu$ can be approximated by the empirical coordinate measure of a convex sum of vectors, each of which permutes the coordinates of a single vector $a$ with $W(\mu_a,\mu)$ small.

\begin{lemma}[Approximating convex sums with vectors] \label{lem:convapp}
Let $\nu \in \mathrm{conv}(\{\mu\})$ be the law of a convex combination $\sum_{i=1}^k \lambda_i Z_i$ of $Z_i \sim \mu$, and let $\varepsilon > 0$. Then there exists $n_0 \in \mathbb{N}$ such that for all $n \geq n_0$ we can find permutations $\sigma_1,\ldots,\sigma_k$ such that for any $a \in W_n$ with $W(\mu_a,\mu) \leq \varepsilon/3$ we have
\begin{align*}
W \left( \mu_{\sum_{i=1}^k \lambda_i \sigma_i a},\nu \right) \leq \varepsilon.
\end{align*}
\end{lemma}

\begin{proof}
Let $T:\mathbb{R}^k \to \mathbb{R}$ be the map $T(x_1,\ldots,x_k) := \sum_{i=1}^k \lambda_i x_i$. Then $\nu = T_\# \Pi$, where $\Pi$ is some probability measure on $\mathbb{R}^k$ coupling $k$ copies of $\mu$.
For all sufficiently large $n$, we can find an array $(b_i^j)_{1 \leq i \leq k,\,1 \leq j \leq n}$ such that
\begin{align*}
\Pi_n := \frac{1}{n} \sum_{j=1}^n \delta_{(b_1^j,\ldots,b_k^j)}
\qquad \text{satisfies} \qquad
W(\Pi,\Pi_n) \leq \varepsilon/3.
\end{align*}
Indeed, the empirical measures of independent samples from $\Pi$ converge to $\Pi$ in Wasserstein distance almost surely, since $\Pi$ has finite first moment.

We can also think of the array as corresponding to $k$ vectors $b_1,\ldots,b_k$, with each $b_i=(b_i^1,\ldots,b_i^n) \in \mathbb{R}^n$. Then $T_\# \Pi_n$ is the empirical measure of $b := \sum_{i=1}^k \lambda_i b_i$ in $\mathbb{R}^n$. Since $T$ is $1$-Lipschitz, we have
\begin{align*}
W(\mu_b,\nu)
= W(T_\# \Pi_n,T_\# \Pi)
\leq W(\Pi_n,\Pi)
\leq \varepsilon/3.
\end{align*}
Moreover, since the projection maps $p_i:\mathbb{R}^k \to \mathbb{R}$ are also $1$-Lipschitz, and $(p_i)_\# \Pi_n = \mu_{b_i}$, we have
\begin{align} \label{eq:ya1}
W(\mu_{b_i},\mu)
= W((p_i)_\# \Pi_n,(p_i)_\# \Pi)
\leq W(\Pi_n,\Pi)
\leq \varepsilon/3,
\end{align}
where we have used the fact that, since $\Pi$ is a coupling of $k$ copies of $\mu$, $(p_i)_\# \Pi = \mu$.

Now there exist vectors $a_1,\ldots,a_k$ in $W_n$ and permutations $\sigma_1,\ldots,\sigma_k$ such that $b_i = \sigma_i a_i$ for each $i$.

Let $a \in W_n$ be any vector with $W(\mu_a,\mu) \leq \varepsilon/3$.
By the triangle inequality,
\begin{align} \label{eq:sumer}
W \left( \mu_{\sum_{i=1}^k \lambda_i \sigma_i a},\nu \right)
\leq
W \left( \mu_{\sum_{i=1}^k \lambda_i \sigma_i a},
\mu_{\sum_{i=1}^k \lambda_i \sigma_i a_i} \right)
+
W \left( \mu_{\sum_{i=1}^k \lambda_i \sigma_i a_i},\nu \right).
\end{align}
First we control the former summand on the right-hand side of \eqref{eq:sumer}. Using the Wasserstein-$\ell^1$-distance inequality and the fact that $a,a_i \in W_n$, we obtain
\begin{align} \label{eq:sumer2}
W \left( \mu_{\sum_{i=1}^k \lambda_i \sigma_i a},
\mu_{\sum_{i=1}^k \lambda_i \sigma_i a_i} \right)
&\leq \frac{1}{n}
\left\lVert
\sum_{i=1}^k \lambda_i \sigma_i a
-
\sum_{i=1}^k \lambda_i \sigma_i a_i
\right\rVert_1
\leq \frac{1}{n} \sum_{i=1}^k \lambda_i
\left\lVert \sigma_i a-\sigma_i a_i \right\rVert_1
\nonumber \\
&= \sum_{i=1}^k \lambda_i W(\mu_a,\mu_{a_i})
= \sum_{i=1}^k \lambda_i W(\mu_a,\mu_{b_i})
\nonumber \\
&\leq \sum_{i=1}^k \lambda_i
\bigl(W(\mu_a,\mu)+W(\mu,\mu_{b_i})\bigr)
\leq 2\varepsilon/3,
\end{align}
where the final inequality follows from $W(\mu_a,\mu) \leq \varepsilon/3$ and \eqref{eq:ya1}.

As for the latter summand on the right-hand side of \eqref{eq:sumer}, since $b = \sum_{i=1}^k \lambda_i \sigma_i a_i$, we have
\begin{align*}
W \left( \mu_{\sum_{i=1}^k \lambda_i \sigma_i a_i},\nu \right)
= W(\mu_b,\nu)
\leq \varepsilon/3.
\end{align*}
Combining this inequality with \eqref{eq:sumer2} in \eqref{eq:sumer} gives the result.
\end{proof}

Endow the symmetric group $S_n$ with the Hamming distance $\mathrm{d}_{\mathrm{Hamm}}:S_n \times S_n \to [0,1]$ defined by
\begin{align*}
\mathrm{d}_{\mathrm{Hamm}}(\sigma,\tau)
:= \frac{1}{n} \sum_{i=1}^n
\mathrm{1}\{\sigma(i)\neq\tau(i)\}.
\end{align*}

That is, up to a scale factor, Hamming distance simply counts the number of differing coordinates.
Given a probability measure $\mu$ with finite first moment, define
$r_\mu:[0,1]\to[0,\infty)$ by
\begin{align*}
r_\mu(\varepsilon)
:=
\sup\left\{
\int_{\mathbb{R}} |x|f(x)\,\mu(\mathrm{d}x)
:
f:\mathbb{R}\to[0,1]\text{ measurable},
\int_{\mathbb{R}}f(x)\,\mu(\mathrm{d}x)\leq\varepsilon
\right\}.
\end{align*}
If $\mu$ has finite first moment, then
$r_\mu(\varepsilon)\downarrow0$ as $\varepsilon\downarrow0$.

\begin{lemma}
Let $\mu,\mu'\in M_1(\mathbb{R})$. Then for every $\varepsilon\in[0,1]$,
\begin{align*}
|r_\mu(\varepsilon)-r_{\mu'}(\varepsilon)|
\leq W(\mu,\mu').
\end{align*}
\end{lemma}

\begin{proof}
Let $(X,X')$ be an optimal coupling of $\mu$ and $\mu'$, so that $\mathbb{E}[|X'-X|] = W(\mu,\mu')$. For any measurable function $f:\mathbb{R} \to [0,1]$ with $\mathbb{E}[f(X)] \leq \varepsilon$, set $g(X') := \mathbb{E}[f(X)\mid X']$. Then
\begin{align} \label{eq:sho0}
\mathbb{E}[|X|f(X)]
\leq
\mathbb{E}[|X-X'|f(X)]
+
\mathbb{E}[|X'|f(X)].
\end{align}
Now
\begin{align} \label{eq:sho1}
\mathbb{E}[|X-X'|f(X)]
\leq \mathbb{E}[|X-X'|]
= W(\mu,\mu').
\end{align}
Also, noting that $\mathbb{E}[g(X')] = \mathbb{E}[f(X)] \leq \varepsilon$ by the tower property, we have
\begin{align} \label{eq:sho2}
\mathbb{E}[|X'|f(X)]
= \mathbb{E}[|X'|g(X')]
\leq r_{\mu'}(\varepsilon).
\end{align}
Using \eqref{eq:sho1} and \eqref{eq:sho2} in \eqref{eq:sho0}, and taking the supremum over $f$, we obtain
$r_\mu(\varepsilon) \leq W(\mu,\mu') + r_{\mu'}(\varepsilon)$.
Combining this with the analogous inequality with the roles of $\mu$ and $\mu'$ interchanged gives the result.
\end{proof}

\begin{lemma} \label{lem:kontrola}
Let $\rho\in[0,1]$, let $\mathrm{d}_{\mathrm{Hamm}}(\sigma,\tau) \leq \rho$, and let $a \in \mathbb{R}^n$ with $W(\mu_a,\mu) \leq \delta$. Then
\begin{align*}
\frac{1}{n}\lVert \sigma a-\tau a\rVert_1
\leq 2r_\mu(\rho)+2\delta.
\end{align*}
\end{lemma}
\begin{proof}
Let $I$ be uniformly distributed on $\{1,\ldots,n\}$, and let $\Gamma$ be the event $\{\sigma^{-1}(I)\neq\tau^{-1}(I)\}$, which has probability at most $\rho$. Writing $(\sigma a)_I$ and $(\tau a)_I$ for the corresponding coordinates, we have
\begin{align*}
\frac{1}{n}\lVert \sigma a-\tau a\rVert_1
&= \mathbb{E}\bigl[|(\sigma a)_I-(\tau a)_I|\bigr] \\
&\leq \mathbb{E}\bigl[
\bigl(|(\sigma a)_I|+|(\tau a)_I|\bigr)\mathrm{1}_\Gamma
\bigr].
\end{align*}
Both $(\sigma a)_I$ and $(\tau a)_I$ have law $\mu_a$. Conditioning $\mathrm{1}_\Gamma$ on each of these random variables gives admissible functions in the definition of $r_{\mu_a}(\rho)$. Consequently,
\begin{align*}
\frac{1}{n}\lVert \sigma a-\tau a\rVert_1
\leq 2r_{\mu_a}(\rho)
\leq 2r_\mu(\rho)+2W(\mu_a,\mu)
\leq 2r_\mu(\rho)+2\delta,
\end{align*}
as required.
\end{proof}
We now record a concentration of measure property on the symmetric group. (This particular application was suggested to the authors by AI.) By Theorem 1.2 and the inequality immediately following it in Samson \cite{samson}, which credits Talagrand \cite{talaPIHES}, for any nonempty subset $A$ of $S_n$ we have
\begin{align*}
\frac{1}{n!}\sum_{\sigma\in S_n}
e^{\frac{n}{16}\mathrm{d}_{\mathrm{Hamm}}(\sigma,A)^2}
\leq \frac{n!}{|A|},
\end{align*}
where
\begin{align*}
\mathrm{d}_{\mathrm{Hamm}}(\sigma,A)
:= \inf_{\tau\in A}\mathrm{d}_{\mathrm{Hamm}}(\sigma,\tau)
\end{align*}
is the distance from $\sigma$ to the set $A$. (Samson does not normalise Hamming distance, whereas we do, hence the factor of $n$ in the exponent.) By Markov's inequality, for any $t \geq 0$ we have
\begin{align} \label{eq:com}
\frac{1}{n!}
\left|\left\{
\sigma\in S_n:
\mathrm{d}_{\mathrm{Hamm}}(\sigma,A)\geq t
\right\}\right|
\leq \frac{n!}{|A|}e^{-\frac{n}{16}t^2}.
\end{align}


The first part of the following proof tracks closely with an argument used in \cite{johnston}; the second part of the proof rests on an idea produced by AI, involving the concentration of measure property above.

\begin{proof}[Proof of Theorem \ref{thm:convexdensity}]
Let $\varepsilon > 0$. Let $(K_n)_{n\geq 1}$ be a sequence of measurable convex sets $K_n \subseteq \mathbb{R}^n$ satisfying $\mu^{\otimes n}(K_n) \geq \varepsilon$. 

Let $\nu$ be an element of $\mathrm{conv}(\{\mu\})$; we would like to show that for every $\delta > 0$ there exists $n_0$ such that whenever $n \geq n_0$ there exists some vector $c$ in $K_n$ such that $W(\mu_c,\nu) \leq \delta$. By \eqref{eq:convdef}, it is enough first to prove the assertion for finite coupled convex combinations and then approximate a general $\nu$ in Wasserstein distance. Thus we may assume that for some $k \geq 1$, $\nu$ is the law of a convex sum $\sum_{i=1}^k \lambda_i Z_i$ of random variables $Z_i$ each distributed like $\mu$. 
Write
\begin{align*}
E_n(\delta) := \{ a \in \mathbb{R}^n : W(\mu_a,\mu) \leq \delta\}. 
\end{align*}
By the Glivenko--Cantelli theorem, $\mu^{\otimes n}(E_n(\delta)) \to 1$ as $n \to \infty$. In particular, there exists $n_0$ such that for all $n \geq n_0$ we have $\mu^{\otimes n}(E_n(\delta)) \geq 1- \varepsilon/2$. It follows that for such $n$, we have
\begin{align*}
\mu^{\otimes n}( E_n(\delta ) \cap K_n) \geq \varepsilon/2.
\end{align*}
Let $\eta_n$ be the law on $W_n$ of the increasingly sorted vector of $n$ independent samples from $\mu$. By permutation invariance, for every measurable $B\subseteq\mathbb{R}^n$,
\begin{align*}
\mu^{\otimes n}(B)=\int_{W_n}\frac{1}{n!}\sum_{\sigma\in S_n}\mathbf{1}\{\sigma a\in B\}\,\eta_n(\mathrm{d}a).
\end{align*}
This formula also holds when $\mu$ has atoms. Applying it to $B=E_n(\delta)\cap K_n$, whose measure is at least $\varepsilon/2$, gives an $a\in W_n$ with at least $(\varepsilon/2)n!$ permutations in $B$.
Note $b \in E_n(\delta) \iff \sigma b \in E_n(\delta)$ for all $\sigma \in S_n$. Given a vector $a \in W_n$, write
\begin{align*}
\Sigma_a := \{ \sigma \in S_n : \sigma a \in K_n \}.
\end{align*}
Then summarising, we have shown that for all $n \geq n_0$,
\begin{align} \label{eq:com0}
\text{there exists a vector $a \in W_n$, with $W(\mu_a,\mu) \leq \delta$, and such that $\# \Sigma_a \geq (\varepsilon/2)n!$}.
\end{align}
Note that $a \in E_n(\delta)$ implies $W(\mu_a,\mu) \leq \delta$. Now, by Lemma \ref{lem:convapp} with its tolerance set to $3\delta$ (and increasing $n_0$ if necessary), there exist elements $\sigma_1,\ldots,\sigma_k \in S_n$ such that
\begin{align} \label{eq:cdef}
W \left(\mu_c , \nu \right) \leq 3\delta, \qquad \text{where $c = \sum_{i=1}^k \lambda_i \sigma_i a$}.
\end{align}
Now $c$ is not, in general, going to be an element of $K_n$. However, we now show that we can construct an element of $K_n$ whose empirical coordinate measure is close to that of $c$. First of all, let us note that since $\mu_{\tau b} = \mu_b$, for any $\tau \in S_n$ we also have 
\begin{align} \label{eq:anysort}
W \left(\mu_{\tau c} , \nu \right) \leq 3\delta.
\end{align}
We would now like to establish that, for a reasonable choice of $t$, there exists some $\tau$ in $S_n$ with the property that each of the permutations $\tau \sigma_1,\ldots,\tau \sigma_k$ lies in a $t$-enlargement 
\begin{align*}
\Sigma_a^t := \{ \sigma \in S_n : \mathrm{d}_{\mathrm{Hamm}}(\sigma,\sigma') \leq t \quad \text{for some $\sigma' \in \Sigma_a$}\}
\end{align*}
 of $\Sigma_a$. 
We do this using concentration of measure and a probabilistic combinatorics argument. 
 By \eqref{eq:com} and \eqref{eq:com0}, 
\begin{align*}
\frac{1}{n!} \# \Sigma_a^t \geq 1 - 2e^{ - nt^2/16}/\varepsilon.
\end{align*}
Choose
\begin{align*}
t_0:=t_0(\varepsilon,k,n)=4\sqrt{\frac{\log(4k/\varepsilon)}{n}}.
\end{align*}
Then
\begin{align} \label{eq:sizer}
\frac{1}{n!} \# \Sigma_a^{t_0} \geq 1-1/(2k).
\end{align}
Now let $\tau$ be uniformly distributed on $S_n$. Then each $\tau \sigma_i$ is also uniformly distributed on $S_n$. It follows from the union bound that 
\begin{align*}
\mathbb{P}( \tau \sigma_i \in \Sigma_a^{t_0} ~ \forall i =1,\ldots,k) \geq 1 - \sum_{i=1}^k \mathbb{P}(  \tau \sigma_i \notin \Sigma_a^{t_0} ) \geq 1/2,
\end{align*}
by \eqref{eq:sizer}. Since the probability is positive, it follows that there exists $\tau$ in $S_n$ such that $\tau \sigma_1,\ldots,\tau \sigma_k$ each lie in $\Sigma_a^{t_0}$. Equivalently, there exists $\tau \in S_n$ and there exist permutations $\sigma_1',\ldots,\sigma_k'$ in $\Sigma_a$ such that
\begin{align*}
\mathrm{d}_{\mathrm{Hamm}}( \sigma_i', \tau \sigma_i) \leq t_0.
\end{align*}
Now by definition, the vectors $\sigma_1' a ,\ldots,\sigma_k' a$ each lie in $K_n$. Since $K_n$ is convex, the vector
\begin{align*}
c' := \sum_{i=1}^k \lambda_i \sigma_i' a 
\end{align*}
lies in $K_n$ also. Now by the triangle inequality we have
\begin{align} \label{eq:toda}
W(\mu_{c'} ,\nu) \leq W(\mu_{c'},\mu_{\tau c}) + W(\mu_{\tau c} ,\nu) \leq W(\mu_{c'},\mu_{\tau c}) + 3\delta
\end{align}
by \eqref{eq:anysort}. It remains to control $W(\mu_{c'},\mu_{\tau c})$. Using the inequality between Wasserstein distances and $\ell^1$ distances to obtain the first inequality below, then \eqref{eq:cdef}, the definition of $c'$ and the triangle inequality to obtain the second, and then finally Lemma \ref{lem:kontrola} to obtain the final inequality we have 
\begin{align} \label{eq:toda2}
W(\mu_{c'},\mu_{\tau c}) \leq \frac{1}{n} \lVert c' - \tau c \rVert_1 \leq \frac{1}{n} \sum_{i=1}^k \lambda_i \lVert \sigma_i' a - \tau \sigma_i a \rVert_1 \leq 2 r_\mu(t_0) + 2 \delta.
\end{align}
Recall that $r_\mu(\rho)\downarrow 0$ as $\rho \downarrow 0$. In particular, there exists $n_1$ sufficiently large so that $t_0(\varepsilon,k,n)\leq1$ and $r_\mu(t_0(\varepsilon,k,n)) \leq \delta$ whenever $n \geq n_1$. It follows that for all $n \geq n_0 \vee n_1$ there exists $c' \in K_n$ such that
\begin{align*}
W(\mu_{c'} ,\nu) \leq 7\delta.
\end{align*}
Since $\delta > 0$ is arbitrary, this completes the proof.
\end{proof}

\subsection{Proof of Theorem~\ref{thm:densityconverse}}

\begin{proof}[Proof of Theorem~\ref{thm:densityconverse}]
By Theorem~\ref{thm:convex}, $\nu$ is not dominated by $\mu$ in convex order. It follows that there exists a convex $1$-Lipschitz function $f$ with the property that $\int f\,\mathrm{d}\mu<\int f\,\mathrm{d}\nu$. 

Choose a real number $b$ such that $\int f\,\mathrm{d}\mu<b < \int f\,\mathrm{d}\nu$, and now define 
\begin{align*}
K_n=\left\{a\in\mathbb R^n:\frac1n\sum_{i=1}^n f(a^i)\leq b\right\}.
\end{align*}

Since $f$ is convex and continuous, the set $K_n$ is closed and convex. 

Set $\delta := \int f \,\mathrm{d}\nu - b > 0$. We now claim that every $a \in K_n$ has $W(\mu_a,\nu) \geq \delta$. Indeed, to see this, note that if $g$ is any $1$-Lipschitz function, and $\mu,\mu'$ are any measures, we have $\int g \mathrm{d}\mu' - \int g \mathrm{d} \mu \leq W(\mu,\mu')$. 
In our setting, it follows that
\begin{align*}
W(\mu_a,\nu)\geq\int f\,\mathrm{d}\nu-\int f\,\mathrm{d}\mu_a
\geq\int f\,\mathrm{d}\nu-b=\delta,
\end{align*}
as claimed.

Finally, note that $\mu^{\otimes n}(K_n)$ is precisely the probability that the random sum $\frac{1}{n}\sum_{i=1}^n f(X_i)$, where $X_i$ are i.i.d.\ with law $\mu$, does not exceed $b$. By the law of large numbers, $\mu^{\otimes n}(K_n)$ converges to $1$ as $n \to \infty$. 
\end{proof}

\subsection{The necessary condition for creating convexity}
\begin{proof}[Proof of Theorem \ref{thm:negativa}]

Suppose that an operation $(\phi_n)_{n \geq 1}$ with $k$ inputs creates convexity, meaning there exists $\varepsilon > 0$ such that for all $n$ and all Borel subsets $A_1,\ldots,A_k$ of $\mathbb{R}^n$ with $\mu^{\otimes n}(A_i)\geq 1- \varepsilon$ there exists a convex Borel set $K_n \subseteq \phi_n(A_1,\ldots,A_k)$ with $\mu^{\otimes n}(K_n) \geq \varepsilon$. 

Let $\delta > 0$. By Glivenko--Cantelli we can choose $n_0(\delta)$ such that $\mu^{\otimes n}(\mathcal{M}_n^{-1}(\{\mu\}^\delta)) \geq 1-\varepsilon$ whenever $n \geq n_0(\delta)$. Since $(\phi_n)_{n \geq 1}$ creates convexity, it follows that there is a sequence $(K_n^\delta)_{n \geq n_0}$ of convex Borel subsets $K^\delta_n \subseteq \mathbb{R}^n$ of product measure at least $\varepsilon$ and such that 
\begin{align*}
K_n^\delta \subseteq \phi_n( \mathcal{M}_n^{-1}(\{\mu\}^\delta),\ldots,\mathcal{M}_n^{-1}(\{\mu\}^\delta)).
\end{align*}

In particular, we have the inclusion
\begin{align*}
\overline{ \bigcup_{n\geq n_0(\delta)} \{ \mu_c : c \in K_n^\delta \} } \subseteq 
\overline{ \bigcup_{n\geq 1} \{ \mu_c : c \in \phi_n(\mathcal{M}_n^{-1}(\{\mu\}^\delta),\ldots,\mathcal{M}_n^{-1}(\{\mu\}^\delta)) \} }. 
\end{align*} 

But by Theorem \ref{thm:convexdensity} we have $\mathrm{conv}(\{\mu\}) \subseteq \overline{ \bigcup_{n\geq n_0(\delta)} \{ \mu_c : c \in K_n^\delta \} }$. Recall the definition of $\Phi(\{\mu\},\ldots,\{\mu\})$:
\begin{align*}
\Phi(\{ \mu\},\ldots,\{\mu\}) := \bigcap_{\delta > 0} \overline{ \bigcup_{n\geq 1} \{ \mu_c : c \in \phi_n(\mathcal{M}_n^{-1}(\{\mu\}^\delta),\ldots,\mathcal{M}_n^{-1}(\{\mu\}^\delta)) \} }.
\end{align*}

It follows that $\mathrm{conv}(\{\mu\}) \subseteq \Phi(\{ \mu\},\ldots,\{\mu\})$, as required.
\end{proof}

\end{document}